\documentclass[11pt,reqno]{amsart}
\usepackage[T1]{fontenc}
\usepackage{lmodern,amssymb,mathtools}
\usepackage[a4paper,textwidth=151mm,textheight=235mm,centering,headheight=14pt,headsep=16pt]{geometry}
\usepackage{microtype}
\usepackage{xcolor}
\definecolor{link}{rgb}{0.08,0.19,0.36}
\usepackage[colorlinks,linkcolor=link,citecolor=link,urlcolor=link,bookmarksnumbered]{hyperref}
\hypersetup{pdftitle={Subcritical parabolic Lane-Emden equation on complete RCD spaces},
 pdfauthor={Chong Song and Jibo Wu}}
\allowdisplaybreaks[2]
\numberwithin{equation}{section}
\newtheorem{theorem}{Theorem}[section]

\newtheorem{lemma}[theorem]{Lemma}
\newtheorem{corollary}[theorem]{Corollary}
\theoremstyle{definition}
\newtheorem{definition}[theorem]{Definition}
\newtheorem{example}[theorem]{Example}
\theoremstyle{remark}
\newtheorem{remark}[theorem]{Remark}
\newcommand{\R}{\mathbb R}
\newcommand{\Ric}{\operatorname{Ric}}
\newcommand{\RCD}{\mathrm{RCD}}
\newcommand{\pS}{p_{\mathrm S}}
\newcommand{\pB}{p_{\mathrm B}}
\newcommand{\dd}{\,\mathrm d}
\newcommand{\ip}[2]{\langle #1,#2\rangle}
\newcommand{\esssup}{\operatorname*{ess\,sup}}
\newcommand{\osc}{\operatorname*{osc}}
\newcommand{\lip}{\operatorname{lip}}
\newcommand{\cL}{\mathcal L}
\newcommand{\cR}{\mathcal R}
\newcommand{\cE}{\mathcal E}
\newcommand{\norm}[1]{\lVert #1\rVert}
\begin{document}
\title[Subcritical parabolic Lane-Emden equation]{Subcritical parabolic Lane-Emden equation\\ on complete RCD spaces}
\author{Chong Song}
\address{School of Mathematical Sciences, Xiamen University, Xiamen, Fujian 361005, P.R. China}
\email{songchong@xmu.edu.cn}
\author{Jibo Wu}
\address{School of Mathematical Sciences, Xiamen University, Xiamen, Fujian 361005, P.R. China}
\email{wujibo@stu.xmu.edu.cn}
\begin{abstract}
We study locally bounded weak solutions of $u_t-\Delta u=u^p$ on
complete $\RCD(-K,N)$ spaces in the full Sobolev subcritical range
$1<p<\pS(N)$. For positive solutions we prove an interior Li--Yau
type gradient estimate and a terminal Li--Yau type gradient estimate
using only the past. When $K=0$, every nonnegative eternal solution vanishes and every
nonnegative ancient solution is spatially constant.
\end{abstract}
\maketitle
\tableofcontents

\section{Introduction}

Let $(M^n,g)$ be a complete connected Riemannian manifold without
boundary. We study
nonnegative solutions of the parabolic Lane--Emden equation
\begin{equation}\label{LE}
                 u_t-\Delta u=u^p, \qquad p>1 ,
\end{equation}
where $\Delta=\operatorname{div}\nabla$. Our purpose is to establish local
gradient estimates under a lower bound on the Ricci curvature and to
classify ancient solutions when the Ricci curvature is nonnegative.
We shall also prove these results on complete metric measure spaces
satisfying the finite dimensional Riemannian curvature-dimension condition.

There are two different questions concerning the time interval in a local
estimate for \eqref{LE}. If a solution exists on both sides of the time
under consideration, how large can it be at that time? If we only know its
past, what can we say about its growth? To see the difference, put $q=p-1$
and consider the family of solutions
\begin{equation}\label{ode}
              U_{T_*}(t)=[q(T_*-t)]^{-1/q},\qquad t<T_* .
\end{equation}
At time zero, $U_{T_*}^q$ can be arbitrarily large even though
$U_{T_*}$ exists for all negative times. Yet $(\log U_{T_*})_t=U_{T_*}^q$.
For a general positive solution we bound $(\log u)_t$ from below
by a positive linear combination of $u^q$ and $|\nabla\log u|^2$,
up to an error determined by the size of the backward cylinder
and the lower curvature bound.

\subsection{Main results}
For $N\ge1$ set
\[
 \pS(N)=
 \begin{cases}
 (N+2)/(N-2),&N>2,\\
 +\infty,&1\le N\le2 .
 \end{cases}
\]
First we state our results on manifolds. Assume $\Ric\ge-Kg$, $K\ge0$, and $1<p<\pS(n)$.
We use open geodesic balls $B_R(o)$ and classical solutions with
left derivatives at an included terminal time.

For $R,T>0$ we write
\[
                   \Lambda=R^{-2}+T^{-1}+K .
\]
We state the estimates at $(o,0)$. In both theorems, equivalence
means that either estimate, if valid on all admissible cylinders,
implies the other. The first estimate is
\emph{interior} since it uses the solution on both sides of $t=0$.

\begin{theorem}[Interior Li--Yau type gradient estimate]\label{interior}
Let $u>0$ solve \eqref{LE} on $B_{2R}(o)\times[-T,T]$.
Then the following two estimates hold at \((o,0)\) and are equivalent as local estimates.

\smallskip
\noindent{\rm (i)} The value of $u$ satisfies
\begin{equation}\label{amp}
                         u^q\le C(n,p)\Lambda .
\end{equation}

\noindent{\rm (ii)} For every $0<\lambda<1$,
\begin{equation}\label{inner}
 \lambda|\nabla\log u|^2+u^q-(\log u)_t\le C(n,p,\lambda)\Lambda .
\end{equation}
\end{theorem}

The bound \eqref{amp} holds also for nonnegative solutions and
immediately gives the following Liouville theorem for eternal
solutions.\footnote{During the preparation of this article, we learned
that Wu and Zhou \cite[Theorem~1]{WZ} independently proved, by a
different method, the corresponding Liouville theorem for positive
classical solutions on $M\times\R$ when $M$ is complete and noncompact,
$n\ge2$ and $\Ric\ge0$.}

\begin{corollary}[Liouville theorem for eternal solutions]\label{eternal}
If $\Ric\ge0$, every nonnegative solution of \eqref{LE} on $M\times\R$
is identically zero.
\end{corollary}

We next assume that the solution is defined only up to time zero.
The family \eqref{ode} shows that no bound of the form \eqref{amp}
can hold at time zero. We can still prove a \emph{terminal} Li--Yau
type gradient estimate by controlling $u_t/u^p$ from below wherever
$u$ is large.

\begin{theorem}[Terminal Li--Yau type gradient estimate]\label{terminal}
Let $u>0$ solve \eqref{LE} on $B_{2R}(o)\times[-T,0]$.
Then the following two estimates hold at \((o,0)\) and are equivalent as local estimates.

\smallskip
\noindent{\rm (i)} There exist $\eta_0,H_0>0$, depending only on $n,p$,
such that
\begin{equation}\label{seed}
         u^q\ge H_0\Lambda\quad\Longrightarrow\quad u_t\ge\eta_0 u^p .
\end{equation}

\noindent{\rm (ii)} For every $0<\lambda<1$ and $0\le\delta<1$,
\begin{equation}\label{back}
 \lambda|\nabla\log u|^2+\delta u^q-(\log u)_t
 \le C(n,p,\lambda,\delta)\Lambda .
\end{equation}
\end{theorem}

\begin{remark}
	The loss in the coefficient of the reaction is essential.
	Example~\ref{endpoint} shows that \eqref{back} fails with $\delta=1$
	for every fixed $\lambda\in(0,1)$.
\end{remark}

For nonnegative ancient solutions with $\Ric\ge0$,
Theorem~\ref{terminal} leads to the following classification.\par\nopagebreak[4]

\begin{theorem}[Classification of ancient solutions]\label{ancient}
If $\Ric\ge0$, every nonnegative ancient solution of
\eqref{LE} on $M\times(-\infty,T)$ is spatially constant, i.e. either $u\equiv0$
or $u(x,t)=U_{T_*}(t)$ for some finite $T_*\ge T$.
\end{theorem}

Finally, we extend these results to locally bounded weak solutions
on $\RCD$ spaces. Although the weak equation is tested only in the
interior of the time interval, the estimate \eqref{back} holds on
the terminal time slice itself.

\begin{theorem}[Extension to RCD spaces]\label{nonsmooth}
	Let $(X,\mathrm d_X,\mu)$ be a complete $\RCD(-K,N)$ space of full
	support, where $K\ge0$ and $1\le N<\infty$. Let $1<p<\pS(N)$
	and let $u$ be a locally bounded weak solution of \eqref{LE}
	in the sense of Definition~\ref{weak}. Then the following hold.
	
	\smallskip
	\noindent{\rm (i)} If $u>0$, Theorems~\ref{interior} and~\ref{terminal}
	hold with $n$ replaced by $N$. The Li--Yau type gradient estimates
	hold at every center for the local slope of $\log u$ and,
	on each time slice, $\mu$-almost everywhere in space for its
	minimal weak upper gradient. At an included terminal time,
	the time derivative is understood as the left derivative.
	
	\smallskip
	\noindent{\rm (ii)} If $K=0$, Corollary~\ref{eternal} and Theorem~\ref{ancient} also hold.
	
	\smallskip
	\noindent{Here all pointwise statements refer to the continuous representative
	of $u$.}
\end{theorem}

\begin{remark}\label{rem:nonnegative}
On both manifolds and $\RCD$ spaces, \eqref{amp} and \eqref{seed}
hold for nonnegative solutions. The gradient estimates
\eqref{inner} and \eqref{back} hold wherever $u>0$. After multiplication
by $u^2$ they extend across the zero set in the form
\[
 \lambda|\nabla u|^2+\delta u^{p+1}-u u_t\le C\Lambda u^2,
\]
where $\delta=1$ in the interior estimate and $0\le\delta<1$ in the
terminal estimate. On $\RCD$ spaces the gradient is understood as
in Theorem~\ref{nonsmooth}, now for $u$ itself. We justify the
extension at the end of Appendix~\ref{app:prescribed}.
\end{remark}

\subsection{Related work}
We first recall the distinction between forward global solutions and
eternal solutions. For the Cauchy problem on $\R^n$, Fujita \cite{F}
proved nonexistence of nontrivial nonnegative global solutions for
$1<p<p_F(n)=1+2/n$ and global existence for suitable small data above this
range. For the critical case we refer to \cite{Hay,KST,Sug}. On
manifolds the corresponding question is closely related to volume
growth and the behavior of the heat kernel. See, for instance, Zhang
\cite{Z99} and Castorina, Mantegazza and Sciunzi \cite{CMS} for equations
with a variable coefficient. In Euclidean space the relevant threshold
for solutions on the whole time axis is the Sobolev exponent $\pS(n)$.
It already occurs in the
work of Gidas and Spruck \cite{GS} on the stationary equation
$-\Delta u=u^p$. For recent local estimates for the elliptic equation
on manifolds and on metric measure spaces we refer to \cite{HWW,HSW,LE}.

In Euclidean space Bidaut-V\'eron \cite{BV} adapted the integral method
of Gidas and Spruck to the parabolic equation and obtained nonexistence
of positive eternal solutions for $1<p<\pB(n)$, where
$\pB(n)=n(n+2)/(n-1)^2$ for $n>1$. Pol\'a\v{c}ik, Quittner and Souplet
\cite{PQS} treated radial solutions in the subcritical range and
developed a doubling argument which relates Liouville theorems to
universal local bounds. After an earlier result for equations with a
gradient structure \cite{Q16}, Quittner \cite{Q} proved the Liouville
theorem for the full range $1<p<\pS(n)$ without a symmetry or growth
condition. His proof uses energy estimates at several scales in
similarity variables and does not apply on general manifolds.
Quittner and Souplet \cite{QS} subsequently obtained
Liouville theorems and universal estimates for nonlinearities without
scale invariance.

For ancient solutions on $\R^n$, Merle and Zaag \cite{MZ} proved
spatial homogeneity under the Type I bound
$u(x,t)\le C(T-t)^{-1/q}$ for all $t<T$. As pointed out in
\cite[after Theorem~4]{Q}, the universal estimate supplies exactly
this hypothesis. Thus both the eternal Liouville theorem and the
classification of ancient solutions are known in Euclidean space
throughout the range considered here. A related local question is how
smallness of $(T-t)^{1/q}u$ near a possible blow-up time $T$
prevents blow-up in a smaller ball. We refer to Giga and Kohn
\cite{GK} and Guo and Souplet \cite{GS18}
for nondegeneracy results of this kind.

On manifolds of nonnegative Ricci curvature, Castorina, Catino and
Mantegazza \cite{CT} observed that the integral argument
of \cite{BV} applies for $n\ge3$ and $1<p<\pB(n)$. In the same paper they treated the
full subcritical range for $n\ge5$ under the additional assumptions
that $u$ is bounded and $u_t\ge0$. Castorina and Mantegazza
\cite{CM} proved spatial constancy of ancient solutions on compact
manifolds with positive Ricci curvature in the range $1<p<\pB(n)$.
For compact manifolds with positive Ricci curvature the subcritical
classification follows from their work and that of Quittner, as
observed in \cite{CCM}.

The differential inequality of Li and Yau \cite{LY} gives another
approach to Liouville theorems. For early work on nonlinear equations
see J.~Li \cite{Li}. For \eqref{LE}, Castorina, Catino and Mantegazza
\cite{CCM} obtained a differential Harnack inequality on manifolds with
nonnegative Ricci curvature for a range of exponents depending on the
dimension. Their inequality implies strict time monotonicity and
decay in the distant past for positive ancient solutions. A matrix
version under additional curvature assumptions was proved by
Ascione, Castorina, Catino and Mantegazza \cite{ACC}.
Lu and Zhu \cite{LZ} obtained Li--Yau
type estimates for a restricted range of $p$ when $\Ric\ge0$
and established \eqref{inner} in the full subcritical range on
$\R^n$, restricted to the first half of the time interval.
Example~\ref{endpoint} shows that this estimate cannot in general
be extended to the terminal time.
Under a Ricci lower bound, J.-Y.~Wu \cite[Theorem~1.3]{JYW}
obtained a terminal estimate with $\delta=1$, at the cost of
an additional term involving $\sup u^q$ over the cylinder.

For $n\ge3$, put
\[
    p_D(n)=\frac{n+2+\sqrt{n^2+8n}}{2(n-1)} .
\]
On complete noncompact manifolds with a Ricci lower bound, Chen,
Du and Ma \cite{CDM} obtained a differential
inequality for positive solutions on $M\times\R$ when $1<p<p_D(n)$.
In our previous work \cite{SW}, we used Nash--Moser iteration to prove terminal Li--Yau type estimates
for equations with a possibly sign-changing variable coefficient.
For the constant coefficient in \eqref{LE} these give \eqref{back}
for some positive pair $(\lambda,\delta)$ when $1<p<p_D(n)$. Recently, Shen, Wang and Wang \cite{SWW} extended this approach
to porous medium equations with variable-coefficient power sources.

On $\RCD$ spaces Garofalo and Mondino \cite{GM} and Jiang \cite{J}
established Li--Yau inequalities for the heat flow.
Zhang and Zhu \cite{ZZ} proved a local estimate for positive weak
solutions of the heat equation by means of a local Bochner inequality.
For semilinear parabolic equations, Lu
\cite{LP} established local differential Harnack
inequalities under additional regularity and structural assumptions.
Here we derive the required regularity of the weak solutions of Theorem~\ref{nonsmooth} in Appendix~\ref{app:reg}.

\subsection{Outline of the proof}
\emph{The interior estimate.}
A lower Ricci bound permits collapse under rescaling. For this
reason we measure the dissipation $\iint u_t^2$ relative to the
volume of a ball. To bound it from above we use the equation in
two ways. On each time slice we treat $u_t$ as the forcing term
in $\Delta u+u^p=u_t$. A weighted Bochner inequality controls the
integral of $u^m$ by the dissipation, up to a volume term. Testing
the parabolic equation by $u_t$ in turn bounds the dissipation
in terms of the integral of $u^{p+1}$. The key point is that in
the subcritical range we can choose $m>p+1$ and use the same
cutoff in both estimates.

If $u$ is large, we rescale about a nearby point so that the new
solution takes the value one there and is bounded by two on a
large cylinder. The mean value inequality now gives a lower bound
for the integral of its $m$-th power. The elliptic estimate turns
this into a lower bound for the dissipation. Comparing the two
bounds cancels the volume and gives \eqref{amp}. For positive
solutions, the Bochner formula and Nash--Moser iteration then
give \eqref{inner}.

\smallskip
\noindent\emph{The terminal estimate.}
At the terminal time $u^q$ can be arbitrarily large. Our first
task is to bound $u_t/u^p$ from below in this regime.
After normalizing $u(o,0)=1$, we use the interior bound \eqref{amp}
and a comparison argument to control $u$ near $(o,0)$ up to the
terminal time. We next
compare the energy of $u$ with that of a function $u-z$ lying
below it. The idea is to replace $u(x,t)$ by its minimum over
the remaining time interval. Wherever $u$ is decreasing, the
difference $z$ then satisfies $z_t=u_t$. We modify this construction
by solving a scalar ordinary differential equation backwards from
zero terminal data. The resulting energy inequality controls the
negative part of $u_t-\eta u^p$. A distance barrier keeps the
variation supported away from the lateral boundary.

To deduce \eqref{back}, set $v=\log u$ and
$F_c=c(|\nabla v|^2+u^q)-v_t$. The difficulty in the Bochner
inequality is the term $qu^qF_c$. When $u^q\ge H_0\Lambda$, \eqref{seed} gives
\[
 qu^q F_c
 \le qu^q\big[c(|\nabla v|^2+u^q)-\eta_0u^q\big]
 \le\frac{qc^2}{4\eta_0}(|\nabla v|^2+u^q)^2 .
\]
For small $c$ the factor $c^2$ allows us to absorb this term
into the negative square in the Bochner inequality, whose
coefficient is of order $c$. We then increase $c$ in finitely
many steps to reach any prescribed value below one.

\smallskip
\noindent\emph{Ancient solutions.}
For $K=0$, letting the backward cylinders exhaust the past in
\eqref{back} gives $\Delta u\ge0$ and $u\le U_T$. For $b<T$ we
apply the Bochner inequality to $\log(U_b-u)$. The sign of
$\Delta u$ gives a negative quadratic term in the inequality for
a weighted gradient, and comparison from arbitrarily early times
forces the gradient to vanish.

\subsection{Organization of the paper}
The proof of Theorem~\ref{interior} begins with the elliptic
estimate in Subsection~\ref{proof:slice}. In
Subsection~\ref{proof:amp} we combine it with an energy estimate
to prove \eqref{amp} and deduce Corollary~\ref{eternal}.
Subsection~\ref{proof:inner} proves the equivalence of
\eqref{amp} and \eqref{inner}.

For Theorem~\ref{terminal}, we normalize the solution and bound it
near the terminal point in Subsection~\ref{proof:normalization}.
The one-sided energy variation in Subsection~\ref{proof:variation}
gives a dissipation inequality, from which we derive \eqref{seed}
in Subsection~\ref{proof:growth}. In Subsection~\ref{proof:reduction}
we deduce \eqref{back} from \eqref{seed} and prove the converse.
We prove Theorem~\ref{ancient} in Subsection~\ref{proof:ancient}
and give the counterexample for $\delta=1$ in
Subsection~\ref{proof:endpoint}.

The proof of Theorem~\ref{nonsmooth} occupies Section~\ref{sec:rcd}.
After defining weak solutions in Subsection~\ref{proof:weak},
we extend \eqref{amp} and Corollary~\ref{eternal} to $\RCD$ spaces
in Subsection~\ref{proof:rcdamp}. Subsection~\ref{proof:rcdgrad}
establishes the interior gradient estimate and reduces the terminal
estimate to \eqref{seed}, which we prove in Subsection~\ref{rcd:growth}.
Subsection~\ref{proof:rcdancient} gives the classification of ancient
solutions. Appendix~\ref{app:reg} supplies the local regularity
and time traces used throughout Section~\ref{sec:rcd}.

\subsection*{Use of AI}
The authors used OpenAI's ChatGPT and Codex during the research and
preparation of this article. The authors take responsibility for the
mathematical arguments and the contents of the article.

\section{The interior Li--Yau type gradient estimate and eternal solutions}\label{sec:inner}

\subsection{Notation and local estimates}
Write $P=\partial_t-\Delta$ and
\[
 Q_r(x,t)=B_r(x)\times(t-r^2,t+r^2),\qquad
 Q_r^-(x,t)=B_r(x)\times(t-r^2,t].
\]
We omit the center when it is clear. We first explain how to
apply the estimates away from the center of a given cylinder.

For example, suppose that $u$ is defined on
$B_{2R}(o)\times(a,b)$ and $(x,t)\in B_R(o)\times(a,b)$.
In Theorem~\ref{interior} take radius parameter $R/2$ and time
parameter $\tfrac12\min\{t-a,b-t\}$. In Theorem~\ref{terminal}
use the same radius parameter and past time length $(t-a)/2$.
Up to a constant, we can therefore replace $\Lambda$ by
\[
 \begin{cases}
 R^{-2}+(t-a)^{-1}+(b-t)^{-1}+K
                 &\text{in \eqref{amp} and \eqref{inner}},\\
 R^{-2}+(t-a)^{-1}+K
                 &\text{in \eqref{seed} and \eqref{back}}.
 \end{cases}
\]
The second bound holds also at $t=b$ if this time is included.
For infinite endpoints we take limits and set the corresponding
reciprocals equal to zero.

Let $\mu$ denote Riemannian volume up to a constant factor.
We write $|E|$ for the measure of $E$ with respect to $\mu$ or
$\mu\otimes\mathrm dt$, as appropriate. At scale $r$ we use
\begin{equation}\label{scaling}
 g_r=r^{-2}g,\qquad u_r(y,s)=r^{2/q}u(y,t+r^2s).
\end{equation}
Since $\Delta_{g_r}=r^2\Delta_g$ and $2+2/q=2p/q$,
\[
 (\partial_s-\Delta_{g_r})u_r(y,s)
     =r^{2p/q}(u_t-\Delta_g u)(y,t+r^2s)=u_r(y,s)^p .
\]
The curvature bound becomes $-Kr^2$ and we may keep $\mu$ fixed.

We choose an auxiliary dimension $d\in\R$ satisfying
\begin{equation}\label{dimension}
  \max\{n,2,2/q\}<d<2+4/q .
\end{equation}
The inequality $n<2+4/q$ is the subcritical condition. The lower
bound $d>2/q$ allows us to choose the weight in
Subsection~\ref{proof:slice}. The upper bound $d<2+4/q$ will
ensure that the dissipation at a large value of $u$ dominates
the loss in volume under rescaling. We fix all auxiliary exponents
in terms of $n,p$. Constants denoted by $C$ may change from line to line.

We recall a few local facts. On balls with $Kr^2\le K_0$ the
Bishop--Gromov inequality and Laplacian comparison give, for
$\rho=\mathrm{dist}(x,\cdot)$,
\begin{equation}\label{comparison}
\begin{aligned}
 \frac{|B_s(x)|}{|B_r(x)|}&\ge C^{-1}(s/r)^d
                                   && (0<s\le r),\\
 \Delta\rho^2&\le C,\qquad |\nabla\rho^2|^2\le4\rho^2
                                   &&\text{on }B_r(x).
\end{aligned}
\end{equation}
Here $C=C(n,K_0)$ and the Laplacian inequality is distributional.
On $B_{2r}(x)$ with $Kr^2\le1$ we use a cutoff $\phi$ with compact
support, equal to one on $B_r(x)$, such that
\begin{equation}\label{cutoff}
 0\le\phi\le1,\qquad r^2(|\nabla\phi|^2+|\Delta\phi|)\le C(n).
\end{equation}
See \cite{CC} and \cite[Lemma~3.1]{MN}. A Lipschitz cutoff with bounded
weak Laplacian suffices.

We also use the local Sobolev, mean value and parabolic Harnack
inequalities with normalized volume, see \cite{LS,SC}. In particular,
if $w\ge0$ satisfies $Pw\le A_*r^{-2}w$ on $Q^-_{2r}$ and $Kr^2\le1$,
then
\begin{equation}\label{mean}
 \esssup_{Q_r^-}w^2\le \frac{C(n,A_*)}{|Q_{2r}^-|}
                   \iint_{Q_{2r}^-}w^2.
\end{equation}
Apply the heat subsolution estimate to $e^{-A_*(t-a)/r^2}w$, where
$a$ is the bottom time. For $Pw=Vw$ with $w\ge0$ and
$0\le V\le A_*r^{-2}$, we also use the Harnack inequality on separated
interior subcylinders. Indeed, let $h$ be the caloric function with
the same parabolic boundary data as $w$ on an interior cylinder
with bottom time $a$. Comparison gives
\[
           e^{-4A_*}w\le e^{-A_*(t-a)/r^2}w\le h\le w ,
\]
since $e^{-A_*(t-a)/r^2}w$ is subcaloric and $w$ is supercaloric.
The Harnack inequality for $h$ gives the desired comparison for $w$.
See Appendix~\ref{app:heat} for the weak formulation.

\subsection{An elliptic estimate with a forcing term}\label{proof:slice}
On each time slice we have $\Delta u+u^p=u_t$. We first use this
identity to estimate the integral of $u^m$ in terms of that of
$u_t^2$. We need $m>p+1$ to absorb the integral of $u^{p+1}$ that
arises in the parabolic energy estimate.

Choose $\theta$ and $m$ so that
\begin{equation}\label{parameters}
 \frac{p}{d+2}<\theta<\min\left\{\frac q2,\frac1{d-2}\right\},
 \qquad m=2(p-\theta)>p+1 .
\end{equation}
Indeed, the two restrictions on $\theta$ are compatible because
\[
 \frac{p}{d+2}<\frac q2\ \Longleftrightarrow\ dq>2,\qquad
 \frac{p}{d+2}<\frac1{d-2}\ \Longleftrightarrow\ (d-2)q<4 .
\]
Moreover, $\theta<q/2$ gives $m>p+1$ and hence
\begin{equation}\label{strict}
                    2m/q>2(p+1)/q=2+4/q>d.
\end{equation}
The bounds $p/(d+2)<\theta<1/(d-2)$ will give the signs of
the two leading terms in the following calculation.

\begin{lemma}\label{slice}
Suppose $Kr^2\le1$ and $U\ge0$ is smooth on $B_{2r}$ with
$\Delta U+U^p=e$. Then
\begin{equation}\label{sliceest}
 \int_{B_r} U^m
 \le C r^{-2m/q}|B_{2r}|+C r^{4\theta/q}\int_{B_{2r}}e^2 .
\end{equation}
In fact, at scale $r=1$, for $\phi$ as in \eqref{cutoff} and any
sufficiently large integer $k$,
\begin{equation}\label{weighted}
 \int\phi^k(1+U)^m\le C|B_2|+C\int\phi^k e^2 ,
\end{equation}
where the constants in \eqref{weighted} may also depend on $k$.
\end{lemma}

\begin{proof}
We prove \eqref{weighted}. Put $W=1+U$ so that negative powers of
$W$ cause no difficulty at the zeros of $U$. All the integrals at
unit scale are over $B_2$.

\smallskip
\noindent\emph{The weighted Bochner inequality.}
The power we seek is $W^m=W^{-2\theta}(W^p)^2$. Since $\Delta W$
contains the term $-U^p$, we look for the weight $W^{-2\theta}$
in front of $(\Delta W)^2$. For a function $h=h(W)$ we start from
\[
 \frac12\Delta|\nabla h|^2
 \ge \frac1d(\Delta h)^2+\ip{\nabla h}{\nabla\Delta h}
             -K|\nabla h|^2 .
\]
Multiply by a nonnegative compactly supported test function $\Psi$
and integrate. We move the Laplacian on the left onto $\Psi$ and use
\[
 \int\Psi\ip{\nabla h}{\nabla\Delta h}
 =-\int\Psi(\Delta h)^2-\int\Delta h\ip{\nabla\Psi}{\nabla h}.
\]
Thus
\begin{equation}\label{iboch}
\begin{aligned}
 0\le{}&\frac12\int|\nabla h|^2\Delta\Psi
         +\int\Delta h\,\ip{\nabla\Psi}{\nabla h}\\
       &+\frac{d-1}{d}\int\Psi(\Delta h)^2
         +K\int\Psi|\nabla h|^2 .
\end{aligned}
\end{equation}
This integration by parts removes the derivative of $\Delta h$.
In particular we will need no bound for $\nabla e$.

Choose $h'(W)=W^{-d\theta}$ and set
\[
 j=(d-1)\theta,\qquad \xi=\phi^k,\qquad \Psi=\xi W^{2j}.
\]
This choice has two features. First,
$\Psi(h')^2=\xi W^{-2\theta}$, as required. Second,
$\tfrac{d-1}{d}\cdot d\theta=j$, so the mixed terms from the second and
third integrals in \eqref{iboch} cancel when no derivative
falls on $\xi$. To see this, we compute
\begin{align*}
 \nabla h&=W^{-d\theta}\nabla W,\\
 \Delta h&=W^{-d\theta}\left(\Delta W-d\theta\frac{|\nabla W|^2}{W}\right),\\
 \nabla\Psi&=W^{2j}\nabla\xi+2j\xi W^{2j-1}\nabla W,\\
 \Delta\Psi&=W^{2j}\Delta\xi+4jW^{2j-1}\ip{\nabla\xi}{\nabla W}\\
 &\quad+2j\xi W^{2j-1}\Delta W
        +2j(2j-1)\xi W^{2j-2}|\nabla W|^2 .
\end{align*}
To collect the terms, write $H=|\nabla W|^2/W$. Substitution yields
\begin{align*}
 \tfrac12 W^{2\theta}|\nabla h|^2\Delta\Psi
  &=j\xi H\Delta W+j(2j-1)\xi H^2\\
  &\quad+\tfrac12|\nabla W|^2\Delta\xi
          +2jH\ip{\nabla\xi}{\nabla W},\\
 W^{2\theta}\Delta h\,\ip{\nabla\Psi}{\nabla h}
  &=2j\xi H(\Delta W-d\theta H)\\
  &\quad+(\Delta W-d\theta H)\ip{\nabla\xi}{\nabla W},\\
 W^{2\theta}\Psi(\Delta h)^2
  &=\xi\big[(\Delta W)^2-2d\theta H\Delta W+d^2\theta^2 H^2\big].
\end{align*}
After multiplying the last line by $(d-1)/d$, the coefficients
of $\xi H\Delta W$ and $\xi H^2$ in the sum are, respectively,
\begin{align*}
 j+2j-2(d-1)\theta&=j,\\
 j(2j-1)-2jd\theta+d(d-1)\theta^2
   &=j[2j-1-d\theta]=-j[1-(d-2)\theta].
\end{align*}
The terms with $\nabla\xi$ combine since $2j-d\theta=(d-2)\theta$.
Thus \eqref{iboch} becomes
\begin{equation}\label{iexpand}
\begin{aligned}
 0\le{}&\int\xi W^{-2\theta}
  \left\{\frac{d-1}{d}(\Delta W)^2+jH\Delta W
                      -j[1-(d-2)\theta]H^2\right\}\\
 &+\int W^{-2\theta}\left(K\xi+\tfrac12\Delta\xi\right)|\nabla W|^2\\
 &+\int W^{-2\theta}[\Delta W+(d-2)\theta H]\ip{\nabla\xi}{\nabla W}.
\end{aligned}
\end{equation}
\smallskip
\noindent\emph{Recovering the power of $W$.}
The coefficient of $H^2$ is already negative. To obtain the same
sign for $W^{2p}$ we use the mixed term $jH\Delta W$. Write
\[
        \Delta W=\tilde e-W^p,\qquad \tilde e=e+W^p-U^p .
\]
The mixed term now contains $-j\int\xi W^{p-2\theta}H$.
To turn this into a negative multiple of $\int\xi W^{2p-2\theta}$,
we test the equation for $W$ against $\xi W^{p-2\theta}$. This gives
\begin{align*}
 \int\xi W^{p-2\theta}(W^p-\tilde e)
 &=\int\ip{\nabla(\xi W^{p-2\theta})}{\nabla W}\\
 &=(p-2\theta)\int\xi W^{p-2\theta}H
     +\int W^{p-2\theta}\ip{\nabla\xi}{\nabla W}.
\end{align*}
Since $p-2\theta>1$, we may solve for the integral involving $H$.
The mixed term becomes
\begin{align*}
 j\int\xi W^{-2\theta}H\Delta W
 &=j\int\xi W^{-2\theta}H\tilde e
   -\frac{j}{p-2\theta}\int\xi W^{-2\theta}(W^{2p}-W^p\tilde e)\\
 &\quad+\frac{j}{p-2\theta}\int W^{p-2\theta}\ip{\nabla\xi}{\nabla W}.
\end{align*}
Expanding $(\Delta W)^2=W^{2p}-2W^p\tilde e+\tilde e^2$ in \eqref{iexpand}
and moving the $W^{2p}$ and $H^2$ terms to the left, we obtain
the two positive coefficients
\[
 \frac{j}{p-2\theta}-\frac{d-1}{d}
 =\frac{(d-1)[(d+2)\theta-p]}{d(p-2\theta)}>0,\qquad
 j[1-(d-2)\theta]>0 .
\]

\smallskip
\noindent\emph{The error terms.}
With the weight $\xi W^{-2\theta}$ understood, the remaining
terms in the first integral satisfy
\[
 \frac{d-1}{d}\tilde e^2+
 \left(\frac{j}{p-2\theta}-\frac{2(d-1)}d\right)W^p\tilde e+jH\tilde e
 \le \varepsilon(W^{2p}+H^2)+C_\varepsilon \tilde e^2 .
\]
We now write the cutoff explicitly. By \eqref{cutoff},
\[
 |\nabla\xi|\le C_k\phi^{k-1},\qquad
 |\Delta\xi|\le k\phi^{k-1}|\Delta\phi|
       +k(k-1)\phi^{k-2}|\nabla\phi|^2\le C_k\phi^{k-2}.
\]
Since $K\le1$, $|\nabla W|^2=WH$ and $|\Delta W|\le W^p+|\tilde e|$,
the curvature and cutoff terms, after removing $W^{-2\theta}$,
are bounded in absolute value by
\[
 C\phi^{k-2}WH+C\phi^{k-1}(W^p+H+|\tilde e|)\sqrt{WH}.
\]
For the second term split $\phi^{k-1}$ as
$\phi^{k/2}\phi^{(k-2)/2}$. Two applications of Young's inequality
then give
\begin{align*}
 C\phi^{k-1}(W^p+H+|\tilde e|)\sqrt{WH}
 &\le\varepsilon\phi^k(W^{2p}+H^2+\tilde e^2)+C_\varepsilon\phi^{k-2}WH,\\
 C_\varepsilon\phi^{k-2}WH
 &\le\varepsilon\phi^kH^2+C'_\varepsilon\phi^{k-4}W^2 .
\end{align*}
Choose $\varepsilon$ small compared with the two positive
coefficients above. Restoring the weight and using $m=2p-2\theta$,
we obtain
\begin{equation}\label{sliceerr}
 \int\phi^k\big(W^m+W^{-2\theta}H^2\big)
 \le C\int\phi^k W^{-2\theta}\tilde e^2+C\int\phi^{k-4}W^{2-2\theta}.
\end{equation}
Since $W\ge1$ and $W^p-U^p\le pW^{p-1}$,
\[
 W^{-2\theta}\tilde e^2\le2e^2+2p^2 W^{m-2}
                    \le2e^2+\varepsilon W^m+C_\varepsilon .
\]
If $\theta\ge1$, the last integrand in \eqref{sliceerr} is bounded
by one. If $\theta<1$, take $k$ large enough that
$k-4\ge k(2-2\theta)/m$. Then
\[
 \phi^{k-4}W^{2-2\theta}\le(\phi^kW^m)^{(2-2\theta)/m}
 \le\varepsilon\phi^k W^m+C_\varepsilon.
\]
Absorbing the two errors in \eqref{sliceerr} gives \eqref{weighted}.

Finally, in the metric $r^{-2}g$ the function $r^{2/q}U$ has forcing
$r^{2p/q}e$. Applying \eqref{weighted} with the original measure gives
\[
 r^{2m/q}\int_{B_r}U^m\le C|B_{2r}|+Cr^{4p/q}\int_{B_{2r}}e^2.
\]
Division by $r^{2m/q}$ proves \eqref{sliceest} since $4p-2m=4\theta$.
\end{proof}

\subsection{Time dissipation and the interior bound}\label{proof:amp}
The preceding lemma holds for $U\ge0$ of class $C^2$ by smooth
approximation on the support of the cutoff, adding a positive
constant tending to zero to preserve nonnegativity. The corresponding
right hand sides converge uniformly to $\Delta U+U^p$ there.
For a classical solution of \eqref{LE} the tests below can be made
by averaging in time as in the proof of Lemma~\ref{regularity}.
Positive solutions are smooth in the interior by parabolic
regularity. All estimates at an included
upper time can first be obtained below it and then passed to the left
limit.

The equation on each slice controls the integral of $(1+u)^m$ by
that of $u_t^2$. We now estimate $u_t^2$ in the other direction.
We keep the same weight in both estimates so that we can absorb
one integral into the other.

\begin{lemma}\label{energy}
Let $K\le1$ and let $u\ge0$ solve \eqref{LE} on $Q_2$. Then
\[
                  \iint_{Q_1}u_t^2\le C|B_2|.
\]
\end{lemma}
\begin{proof}
Take $\zeta(x,t)=\phi(x)\psi(t)$, with $\phi$ as in \eqref{cutoff}
and $0\le\psi\le1$ smooth, compactly supported in $(-4,4)$ and
equal to one on $[-1,1]$, with $|\psi'|\le C$. Choose an integer
$k$ large enough for Lemma~\ref{slice} and such that
\[
 k\ge\frac{4m}{m-p-1},\qquad\text{so that}\qquad
 k-4\ge k\,\frac{p+1}{m}.
\]
Apply \eqref{weighted} on each slice with $e=u_t$, multiply by
$\psi^k$ and integrate in time. This gives
\begin{equation}\label{firsttest}
 \iint\zeta^k(1+u)^m\le C|B_2|+C\iint\zeta^k u_t^2.
\end{equation}
For the converse bound, test \eqref{LE} with $\zeta^ku_t$.
Integration by parts in space gives
\[
 \int\zeta^ku_t^2
 =-\int\zeta^k\partial_t\left(\tfrac12|\nabla u|^2-\frac{u^{p+1}}{p+1}\right)
   -k\int\zeta^{k-1}u_t\ip{\nabla\zeta}{\nabla u}.
\]
Since $\psi$ vanishes near both time endpoints, integration in time
and Young's inequality give
\begin{align*}
 \iint\zeta^k u_t^2
 &=\iint(\zeta^k)_t\left(\tfrac12|\nabla u|^2
                    -\frac{u^{p+1}}{p+1}\right)
   -k\iint\zeta^{k-1}u_t\ip{\nabla\zeta}{\nabla u}\\
 &\le\tfrac12\iint\zeta^k u_t^2+
 C\iint\zeta^{k-2}(|\nabla u|^2+u^{p+1}).
\end{align*}
To control the remaining gradient term, test \eqref{LE} with
$\zeta^{k-2}u$. This time we obtain
\begin{align*}
 \iint\zeta^{k-2}|\nabla u|^2
  &=\iint\zeta^{k-2}u^{p+1}
     +\tfrac12\iint(\zeta^{k-2})_t u^2\\
  &\quad -(k-2)\iint\zeta^{k-3}u\ip{\nabla\zeta}{\nabla u}.
\end{align*}
For the last integrand use
\[
 (k-2)\zeta^{k-3}u|\nabla\zeta||\nabla u|
 \le \tfrac12\zeta^{k-2}|\nabla u|^2+C\zeta^{k-4}u^2 .
\]
Also $|(\zeta^{k-2})_t|\le C\zeta^{k-3}$. Absorbing the first term
on the right and inserting the result in the previous estimate yields
\begin{align*}
 \iint\zeta^k u_t^2
 &\le C\iint\big(\zeta^{k-2}u^{p+1}+\zeta^{k-4}u^2\big)\\
 &\le C\iint\zeta^{k-4}(1+u)^{p+1}.
\end{align*}
Since $0\le\zeta\le1$, our choice of $k$ and $m>p+1$ give
\[
 C\zeta^{k-4}(1+u)^{p+1}
 \le C\big[\zeta^k(1+u)^m\big]^{(p+1)/m}
 \le\varepsilon\zeta^k (1+u)^m+C_\varepsilon.
\]
The first term has exactly the weight in \eqref{firsttest}.
Substituting that estimate gives
\[
 \iint\zeta^ku_t^2\le C\varepsilon\iint\zeta^ku_t^2+C_\varepsilon|B_2|.
\]
Take $C\varepsilon\le1/2$ and recall that $\zeta=1$ on $Q_1$.
\end{proof}

Now we are ready to give the proof of \eqref{amp} in Theorem~\ref{interior}.

\begin{proof}[Proof of \eqref{amp} for nonnegative solutions]
We argue by rescaling at a point where the solution is large.
After rescaling, we obtain a solution $w$ with value one at the
center. If the time dissipation were small, the elliptic estimate
with forcing term $w_t$ would make the integral of $w^m$ small
over a unit time interval. The mean value inequality rules this
out. We compare both integrals with the volume of a unit ball.

\smallskip
\noindent\emph{A lower bound after rescaling.}
We claim that every nonnegative solution $w$ with $w(y,0)=1$
and $w\le2$ on $Q_{2L}(y,0)$ satisfies
\begin{equation}\label{cost}
 \int_{-1}^0\int_{B_{2L}(y)} w_t^2\ge c|B_1(y)| ,
\end{equation}
provided $L=L(n,p)$ is chosen sufficiently large and $KL^2\le1$.
Indeed, $Pw\le2^qw$. By \eqref{mean} at radius $1/2$ and
continuity at $(y,0)$,
\[
 1\le\frac{C}{|B_1(y)|}\int_{-1}^0\int_{B_1(y)}w^2
 \le C\left(\frac1{|B_1(y)|}\int_{-1}^0\int_{B_1(y)}w^m\right)^{2/m}.
\]
This gives a lower bound $c|B_1(y)|$ for the last integral.
On the other hand \eqref{sliceest} and \eqref{comparison} give
\[
 \int_{-1}^0\int_{B_L(y)}w^m
 \le C L^{d-2m/q}|B_1(y)|
       +C L^{4\theta/q}\int_{-1}^0\int_{B_{2L}(y)} w_t^2.
\]
By \eqref{strict} we may fix $L\ge2$ so that the first term is
less than half the preceding lower bound. This proves \eqref{cost}.

\smallskip
\noindent\emph{Choice of the center and scale.}
Suppose $K\le1$ and $u$ is defined on $Q_2(o,0)$. We may assume
$u(o,0)$ is large. Following the doubling argument in \cite{PQS},
choose $(y,s)$ maximizing
\[
 \left(\tfrac12-\max\{\mathrm{dist}(o,x),|t|^{1/2}\}\right)^{2/q}u(x,t)
 \qquad\text{on }\overline Q_{1/2}(o,0).
\]
Write $u_*=u(y,s)$ and $r_*=u_*^{-q/2}$. The distance
$\rho_*=\tfrac12-\max\{\mathrm{dist}(o,y),|s|^{1/2}\}$ satisfies
\[
 \rho_*^{2/q}u_*\ge 2^{-2/q}u(o,0),\qquad
 \frac{\rho_*}{r_*}=\rho_*u_*^{q/2}\ge\tfrac12u(o,0)^{q/2}.
\]
In particular, $u_*\ge u(o,0)$. For $u(o,0)$ large enough we have
$\rho_*-2Lr_*\ge 2^{-q/2}\rho_*>0$. Hence
$Q_{2Lr_*}(y,s)\subset Q_{1/2}(o,0)$.
Throughout this cylinder the distance factor is at least
$\rho_*-2Lr_*$, so maximality gives
\[
 u(x,t)\le\left(\frac{\rho_*}{\rho_*-2Lr_*}\right)^{2/q}u_*\le2u_* .
\]

\smallskip
\noindent\emph{Comparison with the energy bound.}
Use the metric $r_*^{-2}g$ and keep the measure fixed. By
\eqref{scaling} the new solution and its time derivative are
\[
 w(x,t)=u_*^{-1}u(x,s+r_*^2t),\qquad
 w_t(x,t)=u_*^{-p}u_t(x,s+r_*^2t).
\]
Now $w(y,0)=1$, $w\le2$ on the rescaled $Q_{2L}(y,0)$ and
$Kr_*^2L^2\le1$. In the original metric the rescaled balls of
radii $1$ and $2L$ have radii $r_*$ and $2Lr_*$. The measure is
unchanged, while the original time variable $\tau=s+r_*^2t$
satisfies $\dd\tau=r_*^2\dd t$. Thus \eqref{cost} gives
\[
 \int_{s-r_*^2}^{s}\int_{B_{2Lr_*}(y)}u_t^2
              \ge cu_*^{2p}r_*^2|B_{r_*}(y)|.
\]
This cylinder is contained in $Q_1(o,0)$. Lemma~\ref{energy} and
volume comparison give
\[
 C|B_2(o)|\ge\iint_{Q_1}u_t^2
       \ge c u_*^{2p}r_*^2 |B_{r_*}(y)|
       \ge c u_*^{2p}r_*^{d+2}|B_2(o)| .
\]
Here $B_2(o)\subset B_3(y)$, so \eqref{comparison} gives
$|B_{r_*}(y)|\ge cr_*^d |B_2(o)|$. Cancelling the volume, we get
\[
 C\ge u_*^{2p}r_*^{d+2}=u_*^{2p-q(d+2)/2}=u_*^{q\kappa},
 \qquad \kappa=1+\frac2q-\frac d2>0
\]
by \eqref{dimension}. This bounds $u_*$ and hence $u(o,0)$.
No lower bound on $|B_2(o)|$ is needed.

Finally, take $r=\Lambda^{-1/2}/4$ in \eqref{scaling}. Then
$Kr^2\le1$ and $Q_{2r}(o,0)$ lies in the cylinder of
Theorem~\ref{interior}. The unit estimate becomes
$r^2u(o,0)^q\le C$, which proves \eqref{amp}.
\end{proof}

The Liouville theorem for eternal solutions now follows directly.

\begin{proof}[Proof of Corollary~\ref{eternal}]
At any fixed point apply the preceding bound with $K=0$ and let
$R,T\to\infty$.
\end{proof}

\subsection{The logarithmic equation and Nash--Moser iteration}\label{proof:inner}
For a positive solution set $v=\log u$. The equation becomes
\[
 Pv=\frac{Pu}{u}+\frac{|\nabla u|^2}{u^2}=|\nabla v|^2+u^q .
\]
Our aim is to bound
\[
 F_c=cA-v_t,\qquad A=|\nabla v|^2+u^q,\qquad 0<c<1 .
\]
We take the same coefficient for $|\nabla v|^2$ and $u^q$ because
\[
                -\Delta v=A-v_t=F_c+(1-c)A .
\]
Thus on $\{F_c>0\}$ the square of $\Delta v$ controls both
$F_c^2$ and $A^2$.

By the Bochner inequality and the chain rule for $u^q=e^{qv}$,
\begin{align*}
 P|\nabla v|^2
 &\le 2\ip{\nabla v}{\nabla A}+2K|\nabla v|^2-\tfrac2d(\Delta v)^2,\\
 P(u^q)&=qu^q A-q^2u^q|\nabla v|^2 .
\end{align*}
The time derivative satisfies
\[
 Pv_t=\partial_t A=2\ip{\nabla v}{\nabla v_t}+qu^qv_t .
\]
The same drift occurs in the inequalities for $A$ and $v_t$.
Writing $\cL=P-2\ip{\nabla v}{\nabla\,\cdot\,}$, we therefore have
\begin{align*}
 \cL A&\le qu^q A-q^2u^q|\nabla v|^2
          +2K|\nabla v|^2-\tfrac2d(\Delta v)^2,\\
 \cL v_t&=qu^qv_t .
\end{align*}
Taking the difference $c\cL A-\cL v_t$ gives
\begin{equation}\label{boch}
 \begin{aligned}
 \cL F_c\le{}&qu^qF_c-cq^2u^q|\nabla v|^2+2cK|\nabla v|^2\\
             &-\frac{2c}{d}\big[F_c+(1-c)A\big]^2 .
 \end{aligned}
\end{equation}
The following iteration argument from \cite{SW} applies to both
the interior and the terminal estimates.

\begin{lemma}\label{iteration}
Let $Kr^2\le1$ and $P=\partial_t-\Delta$. Let $F,v$ be smooth
on $Q^-_{2r}$ up to its top and let $A$ be locally bounded there.
Suppose that wherever $F>0$,
\begin{equation}\label{coercive}
 PF-2\ip{\nabla v}{\nabla F}\le-\gamma(F^2+A^2)+C_{\rm e}r^{-4},
 \qquad A\ge|\nabla v|^2 ,
\end{equation}
where $\gamma>0$ and $C_{\rm e}\ge0$. Then
$F\le C(n,\gamma,C_{\rm e})r^{-2}$ on $Q^-_r$.
\end{lemma}

\begin{proof}
By \eqref{scaling}, with $F,A$ replaced by $r^2F,r^2A$ in the
rescaled variables, we may take $r=1$. Normalize $|B_2|=1$.

\smallskip
\noindent\emph{Truncation and the drift term.}
Choose $C_0>0$ with $\gamma C_0^2\ge C_{\rm e}$. On $\{F>C_0\}$ we have
$\gamma F^2-C_{\rm e}\ge\gamma(F-C_0)^2$. Hence $w=(F-C_0)_+$
satisfies
\begin{equation}\label{kato}
 Pw\le 2\ip{\nabla v}{\nabla w}
          -\frac{\gamma}{2}\big(w^2+|\nabla v|^2w\big),
\end{equation}
since $2|\nabla v|^2w\le A^2+w^2$. Indeed, in a
convex approximation of the positive part the term containing
the second derivative of the approximating function is nonpositive
in the upper bound for $Pw$.

For $1\le a<b\le2$ choose a space-time cutoff $\xi$ equal to one on
$Q_a^-$, vanishing near the bottom and the lateral boundary of
$Q_b^-$, with $|\xi_t|+|\nabla\xi|^2\le C(b-a)^{-2}$. Testing
\eqref{kato} by $\ell\xi^2w^{\ell-1}$ for $\ell\ge2$ gives
\begin{align*}
 &\frac{\mathrm d}{\mathrm dt}\int\xi^2w^\ell
   +\ell(\ell-1)\int\xi^2w^{\ell-2}|\nabla w|^2
   +\tfrac{\gamma\ell}2\int\xi^2(w^{\ell+1}+|\nabla v|^2w^\ell)\\
 &\qquad\le 2\int|\xi\xi_t|w^\ell
    +2\ell\int\xi w^{\ell-1}(|\nabla\xi|+\xi|\nabla v|)|\nabla w| .
\end{align*}
We use the $|\nabla v|^2w^\ell$ term to control the drift. Indeed,
\[
 2\ell\xi^2w^{\ell-1}|\nabla v||\nabla w|
 \le \frac{\ell(\ell-1)}4\xi^2w^{\ell-2}|\nabla w|^2
         +\frac{4\ell}{\ell-1}\xi^2 |\nabla v|^2w^\ell .
\]
If $\ell-1\ge16/\gamma$, the last term is at most
$\tfrac{\gamma\ell}4\xi^2|\nabla v|^2w^\ell$. For the cutoff term we use
\[
 2\ell\xi w^{\ell-1}|\nabla\xi||\nabla w|
 \le\frac{\ell(\ell-1)}4\xi^2w^{\ell-2}|\nabla w|^2
      +\frac{4\ell}{\ell-1}|\nabla\xi|^2w^\ell .
\]
This leaves half of the gradient term,
\[
 \frac{\ell(\ell-1)}2\iint\xi^2w^{\ell-2}|\nabla w|^2
   =\frac{2(\ell-1)}\ell\iint\xi^2|\nabla w^{\ell/2}|^2 .
\]
The coefficient on the right is at least one. For
$z=\xi w^{\ell/2}$ we have
\[
 |\nabla z|^2\le 2\xi^2|\nabla w^{\ell/2}|^2+2|\nabla\xi|^2w^\ell .
\]
Write $I_\ell(b)=\iint_{Q_b^-}w^\ell$. Integrate first up to an
arbitrary time to bound $\int z^2$, and then up to the top to
bound the space-time integrals. We obtain
\begin{equation}\label{moser}
 \sup_t\int z^2+\iint|\nabla z|^2+\tfrac{\gamma\ell}2\iint\xi^2w^{\ell+1}
       \le \frac{C}{(b-a)^2}I_\ell(b).
\end{equation}
Here $C$ is independent of $\ell$ for $\ell\ge \ell_0=\max\{2,1+16/\gamma\}$.

\smallskip
\noindent\emph{A bound for the initial integral.}
Fix $\ell=\ell_0$. The last term of \eqref{moser} is needed
here to remove the dependence on the solution. Since
$|Q_a^-|\le4$, H\"older's inequality gives
\[
 I_\ell(a)\le |Q_a^-|^{1/(\ell+1)}
       \left(\iint\xi^2 w^{\ell+1}\right)^{\ell/(\ell+1)} .
\]
By \eqref{moser} and Young's inequality,
\[
 I_\ell(a)\le C[(b-a)^{-2}I_\ell(b)]^{\ell/(\ell+1)}
       \le\varepsilon I_\ell(b)+C_\varepsilon(b-a)^{-2\ell}.
\]
Use successive radii $7/4-2^{-j-2}$, $j\ge0$. Iteration through
$k$ steps yields
\[
 I_\ell(3/2)\le\varepsilon^k I_\ell(7/4)
       +C_{\varepsilon,\ell}\sum_{j=0}^{k-1}(\varepsilon 2^{2\ell})^j .
\]
Choose $\varepsilon 2^{2\ell}<1$. For the given solution $I_\ell(7/4)$
is finite, so letting $k\to\infty$ gives $I_\ell(3/2)\le C$
independently of the solution.

\smallskip
\noindent\emph{Iteration to the supremum.}
Write the local spatial Sobolev exponent as $2d_{\rm S}/(d_{\rm S}-2)$,
where $d_{\rm S}>2$ depends only on $n$. Here we only need an
exponent greater than two, so $d_{\rm S}$ need not satisfy the
subcritical restriction on $d$ in \eqref{dimension}.
For $\chi=1+2/d_{\rm S}$, H\"older's inequality on each time slice gives
\[
 \int |z|^{2\chi}
 \le\left(\int z^2\right)^{2/d_{\rm S}}
      \left(\int |z|^{2d_{\rm S}/(d_{\rm S}-2)}\right)^{(d_{\rm S}-2)/d_{\rm S}}.
\]
Apply the Sobolev inequality to the second factor and integrate
in time to obtain
\[
 \iint |z|^{2\chi}\le C\left(\sup_t\int z^2\right)^{2/d_{\rm S}}
                           \iint(|\nabla z|^2+z^2).
\]
Together with \eqref{moser} this gives
\[
 \norm{w}_{L^{\ell\chi}(Q_a^-)}
   \le [C(b-a)^{-2}]^{1/\ell}\norm{w}_{L^\ell(Q_b^-)}.
\]
Take $\ell_j=\ell_0\chi^j$ and radii $1+2^{-j-1}$. Iteration yields
\[
 \norm{w}_{L^\infty(Q_1^-)}
 \le \prod_{j=0}^\infty (C\,4^{j+2})^{1/\ell_j}
      \norm{w}_{L^{\ell_0}(Q_{3/2}^-)}\le C ,
\]
since $\sum_j(1+j)/\ell_j<\infty$. Adding $C_0$ and undoing
the scaling proves the lemma.
\end{proof}

We finish the proof of Theorem~\ref{interior}.

\begin{proof}[Equivalence of \eqref{amp} and \eqref{inner}]
Let $u>0$ be as in Theorem~\ref{interior}.

\smallskip
\noindent\emph{From the bound on $u$ to the gradient estimate.}
Assume \eqref{amp} and put $r=\Lambda^{-1/2}/8$. Recall that
$A=|\nabla v|^2+u^q$ and $F_\lambda=\lambda A-v_t$.
Every point of $Q_{2r}^-(o,0)$ is the center of a two-sided
cylinder with spatial radius $2r$ and time length $r^2$ on
each side inside the original cylinder. Applying \eqref{amp}
there gives $u^q\le Cr^{-2}$. On $\{F_\lambda>0\}$ we have
\begin{align*}
 [F_\lambda+(1-\lambda)A]^2
    &\ge F_\lambda^2+(1-\lambda)^2A^2,\\
 qu^qF_\lambda+2\lambda K|\nabla v|^2
    &\le Cr^{-2}(F_\lambda+A)\\
    &\le \frac{\lambda}{d}F_\lambda^2+
       \frac{\lambda(1-\lambda)^2}{d}A^2+C_\lambda r^{-4}.
\end{align*}
Thus \eqref{boch} implies \eqref{coercive}. By Lemma~\ref{iteration},
at $(o,0)$ we obtain
\[
 \lambda|\nabla v|^2+u^q-v_t=F_\lambda+(1-\lambda)u^q
                   \le C_\lambda r^{-2},
\]
which proves \eqref{inner}.

\smallskip
\noindent\emph{Recovering the bound on $u$ by forward integration.}
Conversely, fix $\lambda=1/2$ in \eqref{inner} and apply it at
$(o,t)$ with time parameter $T/2$ for $0\le t\le T/2$. Dropping
the gradient term gives
\[
 u_t\ge u^p-C\Lambda u\qquad\text{at }(o,t).
\]
If $u(o,0)^q\ge 2C\Lambda$, then $u_t\ge u^p/2$ as long as
$u^q\ge 2C\Lambda$. Thus the condition persists up to $T/2$ and
\[
 u(o,0)^{-q}-u(o,T/2)^{-q}
       =q\int_0^{T/2}\frac{u_t(o,t)}{u(o,t)^p}\dd t\ge\frac{qT}{4}.
\]
In either case $u(o,0)^q\le\max\{2C\Lambda,4/(qT)\}$, proving
\eqref{amp} for positive solutions.
\end{proof}

\section{The terminal Li--Yau type gradient estimate and ancient solutions}\label{sec:back}

Let $u>0$ solve \eqref{LE} on $B_{2R}(o)\times[-T,0]$.
Recall that $v=\log u$, $A=|\nabla v|^2+u^q$ and $F_c=cA-v_t$.
At the terminal time we no longer have an upper bound for $u^q$.
To see why the negative square in \eqref{boch} alone does not
control $qu^qF_c$, consider the right hand side as an algebraic
expression. Setting $|\nabla v|=0$ and $F_c=(1-c)u^q$ gives
\[
 qu^qF_c-\frac{2c}{d}[F_c+(1-c)u^q]^2
      =(1-c)\left(q-\frac{8c(1-c)}d\right)u^{2q}.
\]
Negativity would require $dq<8c(1-c)\le2$, whereas $dq>2$ by
\eqref{dimension}. The missing information is a lower bound for
$u_t/u^p$ where $u^q$ is large. We prove \eqref{seed} by a
one-sided variation of the energy and then use it to control
$qu^qF_c$ in the proof of \eqref{back}.

\subsection{Normalization and a bound up to the terminal time}\label{proof:normalization}
The natural length scale at $(o,0)$
is determined by $u_*=u(o,0)$. Taking $r_*=u_*^{-q/2}$ in \eqref{scaling}
gives
\[
 u_{r_*}(o,0)=1,\qquad
 \partial_s u_{r_*}(o,0)=r_*^{2+2/q}u_t(o,0)=u_*^{-p}u_t(o,0).
\]
Thus it suffices to bound the rescaled time derivative from below
by a positive constant when $u_*^q/\Lambda$ is large.
We shall use a backward time interval of length $L$ inside a
larger cylinder of spatial radius $8L$. Set
\[
                    L=\frac{u_*^{q/2}}{16\sqrt\Lambda}.
\]
Then
\[
 8r_*L=\frac1{2\sqrt\Lambda}\le\frac R2,\qquad
 4r_*^2L^2=\frac1{64\Lambda}\le\frac T{64},\qquad
 (r_*^2K)L^2=\frac{K}{256\Lambda}\le\frac1{256}.
\]
Writing $u$ and $K$ again for the rescaled solution and curvature
parameter, we obtain
\begin{equation}\label{norm}
 u(o,0)=1,\qquad u>0\ \text{on }B_{8L}(o)\times[-4L^2,0],
 \qquad KL^2\le1/256 .
\end{equation}

At a time $-\tau<0$ we can use the interior estimate. For
$y\in B_{3L}(o)$ and $0<\tau\le2L^2$ the cylinder
\[
 B_{\sqrt\tau/2}(y)\times[-5\tau/4,-3\tau/4]
\]
lies in \eqref{norm}. Taking $R=\sqrt\tau/4$ and $T=\tau/4$
in \eqref{amp} and using $K\tau\le1$, we find
\begin{equation}\label{typeI}
  u(y,-\tau)^q\le A_0/\tau,\qquad
  y\in B_{3L}(o),\quad 0<\tau\le2L^2 ,
\end{equation}
where $A_0=A_0(n,p)\ge1$. The bound degenerates as $\tau\downarrow0$.
The following lemma uses the fixed value $u(o,0)=1$ to remove this
degeneracy near $o$.

\begin{lemma}\label{topbound}
There are $r_0\in(0,1/4)$ and $M_0<\infty$, depending only on $n,p$,
such that $u\le M_0$ on $Q^-_{2r_0}(o,0)$ for all sufficiently large $L$.
\end{lemma}

\begin{proof}
Rescale once more by a factor $0<r\le1$ at $(o,0)$ and denote the
solution by $w$. Then
\[
 w(o,0)=r^{2/q},\qquad w(y,t)^q=r^2u(y,r^2t)^q
 \le \frac{A_0}{-t}\quad(t<0)
\]
on the cylinders used below, with distances now measured in the
new metric. We will choose $D\ge2$ and $\delta_0>0$, depending
only on $n,p$, so that
\begin{equation}\label{early}
 \sup_{B_D}w(\cdot,-1)\le\delta_0
       \quad\Longrightarrow\quad \sup_{Q^-_{1/2}}w<1 .
\end{equation}
The second step is to transfer the small value $w(o,0)=r^{2/q}$
back to time $-1$. More precisely, we show that
\begin{equation}\label{propagate}
                 \sup_{B_D}w(\cdot,-1)\le C_Dw(o,0).
\end{equation}
Together, these two estimates give $w<1$ on $Q^-_{1/2}$ as soon
as $C_Dr^{2/q}<\delta_0$. This fixes a scale independent of the
solution. Once $D$ is fixed, we take $L$ sufficiently large that
\eqref{typeI} is available after rescaling on $B_{2D}\times[-2,0)$
and $4D^2r^2K\le1$, uniformly for $r\le1$.

\smallskip
\noindent\emph{A lower barrier for $w^{-q/2}$.}
Set $\omega=w^{-q/2}$. Since $p=1+q$,
\begin{align*}
 P\omega&=-\frac q2 w^{-q/2-1}w^p-\frac{q(q+2)}4 w^{-q/2-2}|\nabla w|^2\\
    &=-\frac q2 w^{q/2}-\left(1+\frac2q\right)w^{q/2}|\nabla\omega|^2 .
\end{align*}
Consequently
\begin{equation}\label{length}
 P\omega=-\frac{q/2+(1+2/q)|\nabla\omega|^2}{\omega},
 \qquad \omega\ge\sqrt{-t/A_0}.
\end{equation}
The upper bound $\sqrt{A_0/(-t)}$ for $1/\omega$ is integrable at
$t=0$. This suggests adding a multiple of $\sqrt{-t}$ to a
spatial barrier with small gradient. Write $\rho=\mathrm{dist}(o,\cdot)$
in the rescaled metric and put
\[
 \varphi=2\ell-4\ell\rho^2/D^2+\ell\sqrt{-t}
               \qquad\text{on }B_D\times[-1,0].
\]
By \eqref{comparison}, for $-1\le t<0$,
\[
 |\nabla\varphi|^2\le\frac{64\ell^2}{D^2},\qquad
 P\varphi\le -\frac{\ell}{2\sqrt{-t}}+\frac{4\ell C_n}{D^2}.
\]
Choose $\ell>1$ so that $\ell>q\sqrt{A_0}$. Next choose $D$
with $D^2\ge C_n$ so large that
\[
 \frac{\ell}{2}>\frac{4\ell C_n}{D^2}
    +\sqrt{A_0}\left(\frac q2+\left(1+\frac2q\right)
                                  \frac{64\ell^2}{D^2}\right).
\]
Since $\sqrt{-t}\le1$, these choices give
\[
 P\varphi\le-\sqrt{\frac{A_0}{-t}}
                 \big[q/2+(1+2/q)|\nabla\varphi|^2\big]
       \le-\frac{q/2+(1+2/q)|\nabla\varphi|^2}{\omega}.
\]
Keeping $\omega$ in the denominator allows $\varphi$ to change sign.
For $F=\varphi-\omega$ subtraction of \eqref{length} gives
\[
 PF\le-\frac{1+2/q}{\omega}\ip{\nabla(\varphi+\omega)}{\nabla F}.
\]
Take $\delta_0=(3\ell)^{-2/q}$. Under the hypothesis of
\eqref{early}, $\omega(\cdot,-1)\ge3\ell\ge\varphi(\cdot,-1)$.
Also $\varphi\le0$ for $\rho\ge\sqrt{3}D/2$. On $[-1,-h]$,
$0<h<1$, the drift is bounded for the given solution. Testing
by $F_+$ and applying Young's inequality gives
\[
 \frac12\frac{\mathrm d}{\mathrm dt}\int F_+^2
    +\frac12\int|\nabla F_+|^2\le C_h\int F_+^2 .
\]
Gronwall's inequality gives $F_+=0$. Letting $h\downarrow0$
and using continuity at zero, we get $\omega\ge\varphi\ge\ell$
on $B_{D/2}\times[-1,0]$. Hence $w\le\ell^{-2/q}<1$
there, as required in \eqref{early}.

\smallskip
\noindent\emph{Comparison with the value at $(o,0)$.}
On $B_{2D}\times[-3/2,-1/4]$ the potential in $Pw=w^q w$
is at most $4A_0$. Thus the parabolic Harnack inequality gives
\[
 \sup_{B_D}w(\cdot,-1)\le C_D\inf_{B_D}w(\cdot,-1/2).
\]
Indeed, join any two points of $B_D$ by a path through $o$ of
length at most $2D$. Divide the path and the time gap into $k$
equal parts. Each time step is $1/(2k)$ and each displacement
is at most $2D/k$. Choosing $k$ a sufficiently large multiple of
$1+D^2$ makes each displacement small compared to $k^{-1/2}$.
We can therefore compare successive values by Harnack cylinders
of radii comparable to $k^{-1/2}$ inside the indicated region.

Write $m_0=\inf_{B_D}w(\cdot,-1/2)$. The Harnack inequality
just proved bounds the earlier supremum by $C_Dm_0$. To compare
$m_0$ with $w(o,0)$ we use only $Pw\ge0$. On $B_D\times[-1/2,0]$
we have
\[
 P\left(m_0\left[1-\frac{\rho^2+C_n(t+1/2)}{D^2}\right]\right)
       =\frac{m_0}{D^2}(\Delta\rho^2-C_n)\le0 .
\]
This subsolution is at most $m_0$ initially and
nonpositive on the lateral boundary. Comparison gives
\[
 w(o,0)\ge m_0\left(1-\frac{C_n}{2D^2}\right)\ge m_0/2 .
\]
This proves \eqref{propagate} after increasing $C_D$.
We fix $r\in(0,1)$ with $C_D r^{2/q}<\delta_0$ and use \eqref{early}.
Undoing the scaling gives the lemma with $r_0=r/4$ and $M_0=r^{-2/q}$.
\end{proof}

\subsubsection*{A local estimate for the time derivative}
We shall need a bound for $u_t$ on the cylinder of
Lemma~\ref{topbound} and also at earlier times, where we use
\eqref{typeI}. In both cases we use the following estimate.
If $0\le u\le M_*$ on $Q_{2r}^-$,
$r^2M_*^q\le A_*$ and $Kr^2\le1$, then
\begin{equation}\label{localder}
                   \sup_{Q_r^-}|u_t|\le C(n,p,A_*)M_*/r^2 .
\end{equation}
To see this, we may assume $M_*>0$. In unit space-time coordinates,
divide $u$ by $M_*$. The resulting function $w$ satisfies
\[
 0\le w\le1,\qquad Pw=aw^p,\qquad a=r^2M_*^q\le A_*.
\]
Use a cutoff $\xi$ on $Q^-_2$ that vanishes near the sides and
bottom and equals one on $Q^-_{7/4}$. Testing by $\xi^2w$ and
discarding the terminal integral of $\xi^2w^2/2$, we get
\[
 \frac12\iint_{Q^-_2}\xi^2|\nabla w|^2
 \le \iint_{Q^-_2}\left[(|\xi\xi_t|+2|\nabla\xi|^2)w^2
                          +a\xi^2 w^{p+1}\right]\le C|B_2| .
\]
On $Q^-_{7/4}$ choose a new cutoff $\xi$ equal to one on
$Q^-_{3/2}$ and test with $\xi^2w_t$. At a fixed time
\begin{align*}
 &\int \xi^2w_t^2+\frac12\frac{\mathrm d}{\mathrm dt}
                  \int \xi^2|\nabla w|^2\\
 &\quad=\int\left(\xi\xi_t|\nabla w|^2
        -2\xi w_t\ip{\nabla\xi}{\nabla w}+a\xi^2 w^p w_t\right)\\
 &\quad\le\frac12\int\xi^2w_t^2
      +C\int\big(|\nabla w|^2+a^2w^{2p}\big).
\end{align*}
Integrating and using the first estimate, we obtain
\[
 \iint_{Q^-_{3/2}} w_t^2
 \le C\iint_{Q^-_{7/4}}\big(|\nabla w|^2+a^2w^{2p}\big)
 \le C|B_2|.
\]
Since $P|w_t|\le apw^q|w_t|\le pA_*|w_t|$, the mean value
inequality \eqref{mean} and volume comparison give, for
$(x,t)\in Q^-_1$,
\[
 |w_t(x,t)|^2\le\frac{C}{|B_{1/4}(x)|}
          \iint_{Q^-_{1/4}(x,t)}w_t^2
   \le C\frac{|B_2(o)|}{|B_{1/4}(x)|}\le C .
\]
Rescaling proves \eqref{localder}.
For the justification by time averaging see the proof of
Lemma~\ref{regularity}.

\subsection{A one-sided variation of the energy}\label{proof:variation}
In the coordinates of \eqref{norm} we have $u(o,0)=1$. We seek
a constant $0<\eta\le1/2$, depending only on $n,p$, such that
$u_t(o,0)\ge\eta/2$ for all sufficiently large $L$. Put
\[
 B=u_t-\eta u^p,\qquad B_-=\max\{-B,0\}.
\]
Then $B_-(o,0)=(\eta-u_t(o,0))_+$. We will show that this
quantity tends to zero as $L\to\infty$.

As we verify in \eqref{evolB} below, $PB_-\le pu^qB_-$.
By Lemma~\ref{topbound}, the potential $pu^q$ is bounded on a
fixed backward cylinder about $(o,0)$. We normalize $|B_1(o)|=1$.
By the mean value inequality \eqref{mean} and volume comparison,
it suffices to prove, for some fixed $r>0$, that
\[
             \iint_{Q^-_{2r}(o,0)} B_-^2\longrightarrow0
                       \qquad (L\to\infty).
\]

The difficulty is to control the effect of the potential at earlier times.
Indeed, \eqref{typeI} allows a growth factor as large as
\[
 \exp\left(\int_{-L}^{-h}\frac{pA_0}{-t}\dd t\right)
       =(L/h)^{pA_0}
\]
when propagating a bound for $|u_t|$ from $-L$ to $-h$.
We avoid this growth by estimating the integral of $B_-^2$
through a one-sided variation of the energy.

\subsubsection*{The energy difference and the future minimum}
To allow the variation $u-z$ to change sign, set
\[
 f(s)=(s_+)^p,\qquad G(s)=\frac{(s_+)^{p+1}}{p+1},\qquad G'=f .
\]
At a fixed time take a nonnegative, compactly supported variation
$z$. We use the energy density $\tfrac12|\nabla u|^2-G(u)$ and
compare $u$ with $u-z$.
The difference of these energies is
\[
 \int\left\{\ip{\nabla u}{\nabla z}
          -\tfrac12|\nabla z|^2+G(u-z)-G(u)\right\}.
\]
All integrals are over the support of $z$, so no assumption on
the total energy is needed. Since
\[
 \int\ip{\nabla u}{\nabla z}
      =-\int z\Delta u=\int(f(u)-u_t)z,
\]
the difference can be written as
\begin{equation}\label{variation}
 \int\left\{-u_tz-\tfrac12|\nabla z|^2+\cR(u,z)\right\},
 \qquad \cR(u,z)=G(u-z)-G(u)+f(u)z .
\end{equation}

From
\[
          \cR(u,z)=\int_0^z[f(u)-f(u-s)]\dd s
\]
and the monotonicity of $f$ we obtain the first line below.
The second line controls the error from varying $u$.
\begin{equation}\label{remainder}
 \begin{aligned}
  0&\le\cR(u,z)\le f(u)z,\qquad
         \cR_z(u,z)=f(u)-f(u-z)\ge0,\\
  0&\le\cR_u(u,z)=f'(u)z-\cR_z(u,z)\le C_pu^{p-2}z^2 .
 \end{aligned}
\end{equation}
In the second line the lower bound follows from the convexity of
$f$. For $z\le u/2$, Taylor's formula gives
\[
 \cR_u(u,z)
 = f(u-z)-f(u)+f'(u)z
 =\int_0^z(z-s)f''(u-s)\dd s
 \le C_pu^{p-2}z^2 ,
\]
since $u/2\le u-s\le u$. For $z>u/2$ we simply use
$\cR_u\le f'(u)z\le2pu^{p-2}z^2$. In particular, even for
$1<p<2$,
\[
               f(u)\cR_u(u,z)\le C_pu^{2q}z^2 .
\]

To control $B_-$, recall that $B=u_t-\eta f(u)$ with $u>0$.
Differentiating \eqref{LE} and using the chain rule gives
\[
 Pu_t=f'(u)u_t,\qquad
 P f(u)=f'(u)f(u)-f''(u)|\nabla u|^2.
\]
Since $f''(u)\ge0$, subtraction and convex approximation of the
negative part give
\begin{equation}\label{evolB}
 PB=f'(u)B+\eta f''(u)|\nabla u|^2\ge f'(u)B,
 \qquad PB_-\le f'(u)B_- .
\end{equation}

We now choose $z$ so that differentiating the energy difference
produces a negative term involving $B_-^2$.
Replace $u_t$ in \eqref{variation} by $B$ and differentiate in time.
After using \eqref{evolB}, the spatial terms in the upper bound
for the derivative combine to give
\[
 \int\big\{-z\Delta B-\ip{\nabla z}{\nabla z_t}\big\}
      =\int\ip{\nabla z}{\nabla(B-z_t)} .
\]
Formally we can cancel these terms by taking $z_t=B$.
The term $-Bz_t$ then gives $-B^2$. However, solving $z_t=B$
with zero terminal data does not ensure $z\ge0$.

To understand the constraint, consider first $\eta=0$ and a terminal
time $-h$. The largest nondecreasing function below $u(x,\cdot)$
on this interval is its future minimum. The corresponding variation is
\[
                 z(x,t)=u(x,t)-\min_{t\le s\le-h}u(x,s).
\]
Where $z>0$, the minimum stays constant locally in $t$, so
$z_t=u_t$. If $u_t<0$ and $t<-h$, a slightly later value of $u$
is smaller and hence $z>0$. This suggests a regularization of the
future minimum construction. We would like to keep $z_t=B$ wherever
$B<0$ and limit the positive part of $z_t$ near $z=0$. We first modify $B$
near the lateral boundary so that $z$ remains compactly supported.

\subsubsection*{Localization and the backward equation}
Fix $0<h<1$ and consider the time interval $[-L,-h]$. We need a
spatial radius large compared with $\sqrt L$ to make the influence
of the lateral boundary negligible near $o$. On the other hand, the
initial energy estimate below contains the volume of the ball
multiplied by $L^{-1-2/q}$. We therefore take
\[
 R_L=\sqrt L\log L,\qquad \Omega=B_{R_L}(o).
\]
Indeed, $R_L/\sqrt L\to\infty$, while
$L^{-1-2/q}R_L^d=L^{d/2-1-2/q}(\log L)^d\to0$ by \eqref{dimension}.
Since $R_L/L\to0$, the cylinder lies well inside the region of
\eqref{typeI}. Writing $\tau=-t$, we have there
\begin{equation}\label{past}
           |u_t|+f(u)\le C\tau^{-p/q},\qquad
           f'(u)\le pA_0/\tau .
\end{equation}
For the bound on $u_t$ in \eqref{past}, apply \eqref{localder}
with $r=\sqrt\tau/4$ at $(y,-\tau)$. On $Q^-_{2r}(y,-\tau)$ the time distance to zero
lies between $\tau$ and $5\tau/4$ and \eqref{typeI} gives
$M_*=(A_0/\tau)^{1/q}$ as an upper bound. Consequently
\[
  r^2 M_*^q=A_0/16,\qquad
  |u_t(y,-\tau)|\le CM_*/r^2\le C\tau^{-1-1/q}
      =C\tau^{-p/q}.
\]

We add to $B$ a supersolution $J$ of the linearized equation.
We need $J$ to dominate $B_-$ near the boundary of $\Omega$ and
to tend to zero on fixed interior cylinders as $L\to\infty$.
Let $\rho=\mathrm{dist}(o,\cdot)$ and fix $\alpha=pA_0+C_n/8$,
where $C_n$ is the bound for $\Delta\rho^2$ in \eqref{comparison}
when $KR_L^2\le1$. Put
\begin{equation}\label{barrier}
 J=C_h(L/\tau)^\alpha
       \exp\left(\frac{\rho^2}{8\tau}-\frac{(\log L)^2}{64}\right),
       \qquad \widehat B=B+J .
\end{equation}
For large $L$ we have $KR_L^2\le(\log L)^2/(256L)\le1$.
For the time and space derivatives we have
\[
 \frac{J_t}{J}=\frac{\alpha}{\tau}+\frac{\rho^2}{8\tau^2},\qquad
 \Delta J\le J\left(\frac{C_n}{8\tau}
                      +\frac{\rho^2}{16\tau^2}\right).
\]
In the second inequality use $\Delta\rho^2\le C_n$ and
$|\nabla\rho^2|^2\le4\rho^2$ in \eqref{comparison}. The exponential
is increasing in $\rho^2$, so the inequality holds weakly across
the cut locus. Thus
\[
 PJ\ge J\left(\frac{\alpha-C_n/8}{\tau}
                 +\frac{\rho^2}{16\tau^2}\right)
           \ge f'(u)J .
\]
When $\rho\ge R_L/2$ we have
$\rho^2/\tau\ge(\log L)^2/4$. Hence
\[
 J\ge C_h\exp\left(\tfrac{1}{64}(\log L)^2\right)
       \ge B_-
\]
if we take $C_h=Ch^{-p/q}$ with $C$ as in \eqref{past}.
For each fixed $R'>h$, on $B_{R'}(o)\times[-R',-h]$ we have
\[
 J\le C_h(L/h)^\alpha\exp\left(\frac{(R')^2}{8h}-\frac{(\log L)^2}{64}\right)
        \longrightarrow0
\]
as $L\to\infty$ with $h$ fixed. We have obtained
\begin{equation}\label{bhat}
        P\widehat B\ge f'(u)\widehat B\quad\text{in }\Omega,\qquad
        \widehat B\ge0\quad\text{on }\Omega\setminus B_{R_L/2}.
\end{equation}

\smallskip
\noindent\emph{The backward equation.}
For $\varepsilon>0$ solve at each spatial point
\begin{equation}\label{reverse}
      z_t=\min\{\widehat B,z/\varepsilon\},
      \qquad z(\cdot,-h)=0 .
\end{equation}
In backward time the right hand side is
$\max\{-\widehat B,-z/\varepsilon\}$, which is nonnegative at
$z=0$. Thus $z\ge0$ by scalar comparison. In the outer annulus
$\widehat B\ge0$, so uniqueness gives $z=0$ there. For fixed
$\varepsilon,L,h$ the function $\widehat B$ is Lipschitz in space
on this cylinder. Subtracting the integral equations at $x$ and $y$ gives
\[
 |z(x,t)-z(y,t)|\le
 \int_t^{-h}\left(
 |\widehat B(x,s)-\widehat B(y,s)|
 +\frac{|z(x,s)-z(y,s)|}{\varepsilon}\right)\dd s.
\]
Gronwall's inequality yields a spatial Lipschitz bound for $z$,
and \eqref{reverse} gives one for $z_t$.
In particular $z,z_t\in L^2((-L,-h);W^{1,2}_0(\Omega))$.
Subsection~\ref{rcd:growth} proves this conclusion directly for Sobolev
data.

\subsubsection*{The dissipation inequality}
We use the energy difference \eqref{variation} with $u_t$ replaced
by $\widehat B=u_t-\eta f(u)+J$. The change introduces a term
$\eta f(u)\cR_u$ in the time derivative. By \eqref{remainder} and
\eqref{typeI} this is at most $\eta C_p A_0^2z^2/\tau^2$.
To absorb it we add a quadratic correction with coefficient
\[
 \sigma(t)=\frac1{4\tau},\qquad \tau=-t,\qquad
 \sigma^2-\tfrac12\sigma'=-\frac1{16\tau^2}.
\]
The derivative of the correction contributes $-\sigma'z^2/2$,
while completing the square in $z_t$ below costs $\sigma^2z^2$.
We thus set
\[
 \begin{aligned}
 \cE(t)&=\int_\Omega\left\{-\widehat Bz-\tfrac12|\nabla z|^2+
                      \cR(u,z)-\tfrac{\sigma}2z^2\right\},\\
 \cR(u,z)&=G(u-z)-G(u)+f(u)z .
 \end{aligned}
\]
To measure the effect of the constraint put
\[
               \mathcal Q=\widehat B-z_t=(\widehat B-z/\varepsilon)_+ .
\]
Differentiating the energy gives
\begin{align*}
 \cE'(t)={}&\int_\Omega
   \left(-\widehat B_tz-\widehat B z_t-\ip{\nabla z}{\nabla z_t}\right)\\
 &+\int_\Omega\left(\cR_u u_t+\cR_z z_t-\sigma zz_t
                                      -\tfrac12\sigma'z^2\right).
\end{align*}
Using $z\ge0$ as a test function in \eqref{bhat}, we obtain
\[
 -\int_\Omega \widehat B_t z
    \le \int_\Omega\ip{\nabla\widehat B}{\nabla z}
                  -\int_\Omega f'(u)\widehat B z .
\]
The two spatial terms therefore combine to give
\[
 \int_\Omega\left(\ip{\nabla\widehat B}{\nabla z}
                    -\ip{\nabla z}{\nabla z_t}\right)
     =\int_\Omega\ip{\nabla z}{\nabla \mathcal Q}.
\]
For the reaction terms use $u_t=\widehat B+\eta f(u)-J$ and
$z_t=\widehat B-\mathcal Q$. By \eqref{remainder},
\begin{align*}
 &-f'(u)z\widehat B+\cR_u u_t+\cR_z z_t\\
 &\qquad=\big(\cR_u+\cR_z-f'(u)z\big)\widehat B
       +(\eta f(u)-J)\cR_u-\cR_z \mathcal Q\\
 &\qquad=(\eta f(u)-J)\cR_u-\cR_z \mathcal Q .
\end{align*}
We conclude that for almost every $t$,
\begin{equation}\label{diffE}
 \begin{split}
 \cE'(t)\le\int_\Omega\big\{&
     -\widehat B z_t+\ip{\nabla z}{\nabla \mathcal Q}-\cR_z \mathcal Q
     -\sigma zz_t-\tfrac12\sigma' z^2\\
   &\hspace{13mm} +(\eta f(u)-J)\cR_u(u,z)\big\}.
 \end{split}
\end{equation}

The dissipation comes from the region $\{\widehat B<0\}$.
There $z_t=\widehat B$ by \eqref{reverse}, so completing the square gives
\[
 -\widehat Bz_t-\sigma zz_t
   =-\tfrac34\widehat B^2
      -\left(\tfrac12\widehat B+\sigma z\right)^2
      +\sigma^2 z^2 .
\]
On $\{\widehat B\ge0\}$ we have $z_t\ge0$, so the left hand
side is nonpositive. In both cases
\[
 -\widehat Bz_t-\sigma zz_t
    \le-\tfrac34(\widehat B_-)^2+\sigma^2z^2 .
\]

To bound the positive contribution of the constraint in
\eqref{reverse}, we complete the square once more. We have
\begin{align*}
 \ip{\nabla z}{\nabla \mathcal Q}
 &=\mathbf 1_{\{\mathcal Q>0\}}
       \left(\ip{\nabla z}{\nabla\widehat B}
                -\varepsilon^{-1}|\nabla z|^2\right)\\
 &=\mathbf 1_{\{\mathcal Q>0\}}\left(
       \tfrac{\varepsilon}{4}|\nabla\widehat B|^2
       -\varepsilon^{-1}\left|\nabla z-\tfrac\varepsilon2
                                      \nabla\widehat B\right|^2\right)
 \le \tfrac{\varepsilon}{4}|\nabla\widehat B|^2.
\end{align*}
Finally, $-\cR_z \mathcal Q$ and $-J\cR_u$ are nonpositive. Using
\eqref{remainder} and \eqref{typeI} for the remaining terms, we find
\begin{align*}
 \left(\sigma^2-\tfrac12\sigma'\right)z^2+\eta f(u)\cR_u
  &\le\left(-\frac{1}{16\tau^2}+\eta C_pu^{2q}\right)z^2\\
  &\le\left(-\frac1{16}+\eta C_pA_0^2\right)\frac{z^2}{\tau^2}.
\end{align*}
Fix $0<\eta\le1/2$ so that $\eta C_p A_0^2\le1/32$.
Substitution in \eqref{diffE} gives
\begin{equation}\label{onediss}
 \cE'(t)+\tfrac34\int_\Omega(\widehat B_-)^2
           \le\tfrac\varepsilon4\int_\Omega|\nabla\widehat B|^2 .
\end{equation}

\subsection{The lower bound for the time derivative}\label{proof:growth}
We use \eqref{onediss} to show that $B_-(o,0)\to0$ as $L\to\infty$
in the normalization \eqref{norm}. Since $B_-(o,0)=(\eta-u_t(o,0))_+$,
this gives the required lower bound at the terminal point.

\begin{proof}[Proof of \eqref{seed}]
We first let $\varepsilon\downarrow0$ for fixed $L,h$, since the
bound on $\nabla\widehat B$ need not be uniform in either parameter.
We then let $L\to\infty$ with $h$ fixed so that $J$ tends to zero
near $o$. Finally, Lemma~\ref{topbound} allows us to control the
remaining interval $[-h,0]$ as $h\downarrow0$.

Recall that $|B_1(o)|=1$. The terminal condition
in \eqref{reverse} holds in $W^{1,2}_0(\Omega)$, since $z_t$ is
square integrable with values in this space and
$z(t)=-\int_t^{-h}z_t(\xi)\dd\xi$. In particular the terminal
Dirichlet energy vanishes and $\cE(-h)=0$. At the initial time
$\cR\le f(u)z$ and $J\ge0$ give the upper bound
$(B_-+f(u))z-\sigma z^2/2$ for the integrand of $\cE$.
Since $1/(2\sigma(-L))=2L$, completing the square at $t=-L$
and using \eqref{past} gives
\begin{align*}
 (B_-+f(u))z-\tfrac{\sigma}2 z^2
 &\le \frac{(B_-+f(u))^2}{2\sigma}
 \le 2L\big(|u_t|+(1+\eta)u^p\big)^2\\
 &\le C L^{1-2p/q}.
\end{align*}
Integrating, we obtain
\begin{equation}\label{init}
 \cE(-L)\le C L^{-1-2/q}|B_{R_L}|
    \le C L^{-\kappa}(\log L)^d .
\end{equation}
Here the same exponent $\kappa=1+2/q-d/2>0$ as in the proof
of \eqref{amp} occurs, since \eqref{comparison} gives
\[
 |B_{R_L}|\le C R_L^d=C L^{d/2}(\log L)^d,\qquad
 1-2p/q+d/2=-\kappa<0.
\]

Integrating \eqref{onediss} from $-L$ to $-h$ gives
\[
 \tfrac34\int_{-L}^{-h}\int_\Omega(\widehat B_-)^2
 \le\cE(-L)-\cE(-h)
       +\tfrac\varepsilon4\int_{-L}^{-h}\int_\Omega|\nabla\widehat B|^2 .
\]
The function $z$ depends on $\varepsilon$, but the endpoint
bound \eqref{init} is uniform in $\varepsilon$. Moreover, for
fixed $L,h$ the integral of $|\nabla\widehat B|^2$ is finite and
independent of $\varepsilon$. Letting $\varepsilon\downarrow0$ gives
\[
 \int_{-L}^{-h}\int_\Omega(\widehat B_-)^2
           \le C L^{-\kappa}(\log L)^d .
\]
There is no need to pass to a limit in the backward equation.

Fix $r=r_0/4$ with $r_0$ from Lemma~\ref{topbound}. On $Q^-_{2r}$
both $B_-$ and $f'(u)$ are uniformly bounded by that lemma and
\eqref{localder}. Fix $0<h<4r^2$. We use $B_-\le\widehat B_-+J$
on $[-4r^2,-h]$ and the uniform bound for $B_-$ on $[-h,0]$ to get
\[
 \iint_{Q^-_{2r}} (B_-)^2
 \le C L^{-\kappa}(\log L)^d+
      2\int_{-4r^2}^{-h}\int_{B_{2r}}J^2+Ch .
\]
Here $|B_{2r}|\le1$. For each fixed $h$, the decay of $J$
in \eqref{barrier} gives
\[
 \limsup_{L\to\infty}\iint_{Q^-_{2r}}(B_-)^2\le Ch .
\]
Letting $h\downarrow0$ now proves $\iint_{Q^-_{2r}}(B_-)^2\to0$
along every sequence of normalized solutions with $L\to\infty$.

By \eqref{comparison}, $|B_{2r}|\ge c(n,p)>0$. Applying
\eqref{mean} to $B_-$ in \eqref{evolB} gives
\[
 B_-(o,0)^2\le\frac{C}{4r^2|B_{2r}|}\iint_{Q^-_{2r}}(B_-)^2
             \longrightarrow0.
\]
Since $u(o,0)=1$, we have $B_-(o,0)=(\eta-u_t(o,0))_+$.
It follows that $u_t(o,0)\ge\eta/2$ whenever $L$ exceeds a
constant depending only on $n,p$. Otherwise a sequence violating
this bound would contradict the preceding limit. Returning to
the original scale proves \eqref{seed} with $\eta_0=\eta/2$ and
$H_0$ chosen so that $L=u_*^{q/2}/(16\sqrt\Lambda)$ exceeds this constant.
\end{proof}

\subsection{Proof of Theorem~\ref*{terminal}}\label{proof:reduction}
We return to the original cylinder $B_{2R}(o)\times[-T,0]$.
The lower bound \eqref{seed} is now available on every admissible
backward cylinder. Recall that $v=\log u$, $A=|\nabla v|^2+u^q$
and $F_c=cA-v_t$.

\begin{proof}[From \eqref{seed} to \eqref{back}]
Fix $0<\lambda<1$ and $0\le\delta<1$, and set
$c_*=\max\{\lambda,\delta\}<1$. Since
\[
 \lambda|\nabla v|^2+\delta u^q-v_t\le F_{c_*},
\]
it suffices to prove $F_{c_*}\le C_{c_*}\Lambda$ at the top center.
We first obtain this bound for a small coefficient and then increase
it in finitely many steps.

\smallskip
\noindent\emph{The estimate for small $c$.}
Set
$r=\Lambda^{-1/2}/8$. Every point in $Q^-_{2r}(o,0)$ is the top
center of a backward cylinder of radius $2r$ and time length $r^2$
contained in the original cylinder. Hence, by \eqref{seed},
\[
              u^q\ge C_1 r^{-2}\quad\Longrightarrow\quad v_t\ge\eta_0 u^q
              \qquad\text{in }Q^-_{2r}(o,0).
\]
On this set, completing the square in $u^q$ gives
\begin{equation}\label{gain}
\begin{aligned}
 qu^qF_c&\le qu^q(cA-\eta_0 u^q)\\
      &=\frac{qc^2}{4\eta_0}A^2-
                 q\eta_0\left(u^q-\frac{cA}{2\eta_0}\right)^2
       \le\frac{qc^2}{4\eta_0}A^2 .
\end{aligned}
\end{equation}
On the remaining set, if $F_c>0$, the same term is bounded by
$C_1qr^{-2}F_c$. Take $c_0\in(0,1)$ so small that
\[
           \frac{q c_0^2}{4\eta_0}\le\frac{c_0(1-c_0)^2}{d}.
\]
On $\{F_{c_0}>0\}$ we have
\[
  [F_{c_0}+(1-c_0)A]^2\ge F_{c_0}^2+(1-c_0)^2 A^2 .
\]
Combining both cases in \eqref{boch} and using $K\le r^{-2}$
and $|\nabla v|^2\le A$, we obtain
\begin{align*}
 \cL F_{c_0}
 &\le -\frac{2c_0}{d} F_{c_0}^2-\frac{c_0(1-c_0)^2}{d}A^2
        +C_1qr^{-2}F_{c_0}+2c_0r^{-2}A\\
 &\le -\frac{c_0}{d}F_{c_0}^2-\frac{c_0(1-c_0)^2}{2d}A^2
         +Cr^{-4}.
\end{align*}
In the second line we used Young's inequality on the two linear
terms. This is \eqref{coercive}, so Lemma~\ref{iteration} gives
$F_{c_0}(o,0)\le C_{c_0}\Lambda$.

\smallskip
\noindent\emph{Increasing the coefficient.}
Suppose now that $F_c\le C_c\Lambda$ has been proved at the top
center of every admissible cylinder. Localizing as above gives
$F_c\le C'_cr^{-2}$ in $Q^-_{2r}(o,0)$. For $c<c'<1$ we have
\[
 qu^qF_{c'}=qu^q[F_c+(c'-c)A]
       \le q C'_c r^{-2}A+q(c'-c)A^2 .
\]
The first term on the right is linear in $A$ and can again be
absorbed by Young's inequality. To leave half of the negative
$A^2$ term in \eqref{boch} for this purpose, it suffices that
\[
             q(c'-c)\le\frac{c'(1-c')^2}{d}.
\]
If $c_*\le c_0$, then $F_{c_*}\le F_{c_0}$. Otherwise, for
$c_0\le c<c'\le c_*$ we have $c'(1-c')^2\ge c_0(1-c_*)^2$.
Partition $[c_0,c_*]$ into intervals
of length at most $c_0(1-c_*)^2/(dq)$. Applying
Lemma~\ref{iteration} at each step proves the estimate for $c_*$.
The number of steps depends only on $n,p,c_*$. This proves
\eqref{back}.
\end{proof}

\begin{proof}[From \eqref{back} to \eqref{seed}]
Take $\lambda=\delta=1/2$
in \eqref{back} and discard the gradient term. Then
\[
 \frac{u_t}{u}\ge \tfrac12 u^q-C\Lambda\ge\tfrac14u^q
             \qquad\text{if }u^q\ge4C\Lambda .
\]
This gives \eqref{seed} with $\eta_0=1/4$ and $H_0=4C$ and completes the proof.
\end{proof}

\noindent\emph{Two-sided cylinders.}
If $u$ also exists up to time $T$, we can recover \eqref{inner}
from \eqref{back}.
Indeed, apply \eqref{seed} at $(o,t)$ for $0\le t\le T/2$ with
past time length $T$. The forward integration used in
Subsection~\ref{proof:inner}, now with $\eta_0$ in place of $1/2$,
gives \eqref{amp}. This controls the missing term $(1-\delta)u^q$
in \eqref{back}.

\subsection{Spatial constancy of ancient solutions}\label{proof:ancient}
We use the terminal estimate to compare an ancient solution with
a spatially constant solution that blows up at an earlier time.

\begin{proof}[Proof of Theorem~\ref{ancient}]
First let $u>0$. Applying \eqref{back} at an arbitrary point and
letting the radius and past time length tend to infinity gives
\[
  (\log u)_t\ge \lambda|\nabla\log u|^2+\delta u^q
                         \qquad(0<\lambda,\delta<1).
\]
Let both coefficients tend to one and use $\Delta u=u_t-u^p$.
Then
\begin{equation}\label{subh}
          u_t\ge u^p+\frac{|\nabla u|^2}{u},
          \qquad \Delta u\ge0 .
\end{equation}
In fact, for $t<t'<T$ we can integrate
$\partial_t(u^{-q})\le-q$ to obtain
\[
       u(x,t)^{-q}\ge u(x,t')^{-q}+q(t'-t)\ge q(t'-t).
\]
Letting $t'\uparrow T$ gives $u(x,t)\le U_T(t)$.
Although \eqref{subh} implies $\Delta\log u\ge0$, it gives no
positive multiple of $|\nabla\log u|^2$ as a lower bound for
$\Delta\log u$. For the logarithm of a positive difference between
a spatially constant solution and $u$, both terms in the Laplacian
have the same sign.

\smallskip
\noindent\emph{An estimate for the difference.}
Fix $b<T$ and put
\[
 U_b(t)=[q(b-t)]^{-1/q},\qquad W_b(x,t)=U_b(t)-u(x,t),\qquad t<b.
\]
Since $b<T$, we have $W_b\ge U_b-U_T>0$. Thus $W_b$ is bounded
away from zero on every compact time interval in $(-\infty,b)$.
We have
\[
   PW_b=aW_b,\qquad
   a(u,t)=\frac{U_b^p-u^p}{U_b-u}
     =p\int_0^1[(1-\xi)U_b+\xi u]^q\dd\xi .
\]
The integral shows that $a$ is increasing in $u$ and
$a\le pU_b^q=p/[q(b-t)]$. Write $\psi=\log W_b$. Since
$\nabla W_b=-\nabla u$, we obtain
\[
 P\psi=|\nabla\psi|^2+a,\qquad
 \ip{\nabla\psi}{\nabla a}=-\frac{a_u}{W_b}|\nabla u|^2\le0 .
\]
By \eqref{subh},
\[
 \Delta\psi=\frac{\Delta W_b}{W_b}-|\nabla\psi|^2
            =-\frac{\Delta u}{W_b}-|\nabla\psi|^2\le-|\nabla\psi|^2 .
\]
In particular $(\Delta\psi)^2\ge|\nabla\psi|^4$. The Bochner inequality
therefore gives
\begin{align*}
 P|\nabla\psi|^2&\le 2\ip{\nabla\psi}{\nabla(|\nabla\psi|^2+a)}-\frac2d(\Delta\psi)^2\\
     &\le 2\ip{\nabla\psi}{\nabla |\nabla\psi|^2}-\frac2d|\nabla\psi|^4 .
\end{align*}
Multiplying by $W_b$ cancels the drift, since $W_b\nabla\psi=\nabla W_b$.
Indeed,
\begin{align*}
 P(W_b |\nabla\psi|^2)
  &=W_b P |\nabla\psi|^2+aW_b |\nabla\psi|^2-2\ip{\nabla W_b}{\nabla |\nabla\psi|^2}\\
  &\le aW_b |\nabla\psi|^2-\tfrac2d W_b |\nabla\psi|^4 .
\end{align*}
Since $a\le p/[q(b-t)]$, we choose a weight with logarithmic
derivative $-p/[q(b-t)]$ to absorb the linear term. This gives
\[
                  \mathcal Z=(b-t)^{p/q}W_b|\nabla\psi|^2 .
\]
Indeed,
\begin{align*}
 P\mathcal Z
 &\le\left(a-\frac p{q(b-t)}\right)\mathcal Z-\frac2d (b-t)^{p/q}W_b |\nabla\psi|^4\\
 &\le-\frac{2}{d\,(b-t)^{p/q}W_b}\mathcal Z^2 .
\end{align*}
Since $(b-t)^{p/q}W_b\le (b-t)^{p/q}U_b=q^{-1/q}(b-t)$, we conclude that
\begin{equation}\label{rigid}
 P\mathcal Z\le-\frac{c}{b-t}\mathcal Z^2,
                         \qquad c=\frac{2q^{1/q}}{d}.
\end{equation}

\smallskip
\noindent\emph{Comparison on a finite time interval.}
Fix $a_0<t_0<b$. On $[a_0,t_0]$ we have
$\mathcal Z\le C(a_0,t_0,b,T)$ uniformly in space. Indeed, $u\le U_T$
on a slightly larger interval, \eqref{localder} bounds $u_t$ by
using a fixed small radius, and \eqref{subh} bounds $|\nabla u|^2$
by $u u_t$. Let $\rho=\mathrm{dist}(o,\cdot)$. Since
$\Delta\rho^2\le C_n$ by \eqref{comparison}, we have $P\Phi\ge0$
for
\[
 \Phi=\frac{C_1}{R^2}\big[\rho^2+C_n(t-a_0)\big],\qquad C_1>0 .
\]
On $B_R(o)\setminus B_{R/2}(o)$ we have
$\Phi\ge C_1/4$, so we can choose $C_1$ large enough that $\Phi$
dominates $\mathcal Z$ there. To control the initial values, set
\[
              y(t)=\left[c\log\frac{b-a_0}{b-t}\right]^{-1}.
\]
It solves $y'=-cy^2/(b-t)$ and tends to infinity as $t\downarrow a_0$.
Start at a time sufficiently close to $a_0$ that $y$ dominates
the uniform bound for $\mathcal Z$. On the set where
$\mathcal Z-y-\Phi>0$ we have
\[
 P(\mathcal Z-y-\Phi)\le-\frac{c}{b-t}(\mathcal Z^2-y^2)\le0 .
\]
Testing by the compactly supported positive part gives
\[
 \frac12\frac{\mathrm d}{\mathrm dt}\int(\mathcal Z-y-\Phi)_+^2
           +\int|\nabla(\mathcal Z-y-\Phi)_+|^2\le0 .
\]
The first integral vanishes at the starting time, so
$\mathcal Z\le y+\Phi$. At a given $x$, let $R\to\infty$ with
$a_0$ fixed. Since $C_1$ is independent of $R$, we obtain
\[
  0\le\mathcal Z(x,t_0)\le\left[c\log\frac{b-a_0}{b-t_0}\right]^{-1}
                        \longrightarrow0\qquad(a_0\to-\infty).
\]
It follows that $\nabla u(\cdot,t_0)=0$. As $t_0<b<T$ were
arbitrary, $u$ is spatially constant. Solving $u_t=u^p$ gives
\eqref{ode} with $T_*\ge T$.

\smallskip
\noindent\emph{Nonnegative solutions.}
If a nonnegative solution vanishes at a point at time $a_0$,
the local Harnack inequality applied to $Pu=u^q u$ along chains
implies that it vanishes at all earlier times, and hence on the
whole slice at $a_0$. To propagate this conclusion forward, fix
$a_0<t_0<T$ and put $\tau=(T-t_0)/2$. Applying \eqref{amp}
for nonnegative solutions at each $(x,t)\in M\times[a_0,t_0]$
with radius parameter $\sqrt{\tau}$ and time parameter $\tau$
gives a uniform bound $u\le M_1$ there.
Consequently,
\[
 P\big(e^{-M_1^q(t-a_0)}u\big)
       =e^{-M_1^q(t-a_0)}(u^q-M_1^q)u\le0 .
\]
Comparison with the preceding $\Phi$ with $C_1>4M_1$, followed
by $R\to\infty$, gives $u=0$ up to $t_0$.
Since $t_0<T$ was arbitrary, the solution vanishes identically.
\end{proof}

\subsection{The coefficient of the reaction}\label{proof:endpoint}
The next example explains the difference between the coefficients
of $u^q$ in \eqref{inner} and \eqref{back}. We construct a solution
that becomes unbounded at one point of a spatial interval and stays
bounded at every other point. The estimate with $\delta=1$ would
force blow-up on a whole subinterval.

\begin{example}\label{endpoint}
For every $p>1$ and every $0<\lambda<1$ the estimate
\eqref{back} with $\delta=1$ fails on Euclidean balls.
\end{example}
\begin{proof}
It suffices to construct a solution on the circle. Its periodic
lift to $\R$, extended to $\R^n$ by taking it to depend only on the
first coordinate $x$, solves \eqref{LE} on every Euclidean ball.
Consider the $2\pi$-periodic solution of $u_t-u_{xx}=u^p$ with
initial data $a_*+1+\cos x$, where $a_*$ is large. By comparison with
the spatially constant solution starting from $a_*$, the maximal
existence time $T_0$ is finite. If the supremum norm were bounded
up to $T_0$, the heat semigroup integral equation on the circle
would give a uniform time of existence from every $t<T_0$, since
the reaction is Lipschitz on bounded positive intervals. This would
extend the solution beyond $T_0$. By symmetry $u_x=0$ at $0$ and
$\pi$. The equation $Pu_x=pu^{p-1}u_x$ and the initial sign of
$u_x$ give $u_x\le0$ on $[0,\pi]$. Thus the maximum is attained
at $0$ and $u(0,t)$ is unbounded as $t\uparrow T_0$.

We show that $u(x,t)$ stays bounded for each $0<x\le\pi$, using
a variant of the auxiliary function of Friedman and McLeod \cite{FM}.
Fix $1<\ell<p$ and put $J_\varepsilon=u_x+\varepsilon\sin x\,u^\ell$.
The product rule gives
\begin{align*}
 P(\sin x\,u^\ell)
 &=\sin x\left(u^\ell+\ell u^{p+\ell-1}
                  -\ell(\ell-1)u^{\ell-2}u_x^2\right)\\
 &\quad-2\ell\cos x\,u^{\ell-1}u_x .
\end{align*}
Use $Pu_x=pu^{p-1}u_x$ and substitute
$u_x=J_\varepsilon-\varepsilon\sin x\,u^\ell$ in the last term. Dropping
the nonpositive term containing $u_x^2$ and using $\cos x\le1$,
we find, for $0<x<\pi$,
\begin{align*}
 &(P-pu^{p-1}+2\varepsilon\ell\cos x\,u^{\ell-1})J_\varepsilon\\
 &\qquad\le \varepsilon\sin x\,u^\ell
        \big[1-(p-\ell)u^{p-1}+2\varepsilon\ell u^{\ell-1}\big].
\end{align*}
Choose $a_*\ge1$ so large that $a_*^{1-p}+2\ell a_*^{\ell-p}\le p-\ell$,
and then take $0<\varepsilon\le(a_*+2)^{-\ell}$. Since $u\ge a_*$,
division by $u^{p-1}$ shows that the bracket is nonpositive.
Also,
\[
 J_\varepsilon(x,0)=\sin x\big[\varepsilon(a_*+1+\cos x)^\ell-1\big]\le0,
       \qquad J_\varepsilon(0,t)=J_\varepsilon(\pi,t)=0 .
\]
The maximum principle on every closed time interval below $T_0$
gives $J_\varepsilon\le0$. Hence
\[
 \partial_x(u^{1-\ell})=(1-\ell)u^{-\ell}u_x
       \ge(\ell-1)\varepsilon\sin x .
\]
Integration from $0$ to $x$ gives
\[
 u(x,t)^{1-\ell}\ge u(0,t)^{1-\ell}
           +(\ell-1)\varepsilon(1-\cos x)
           \ge(\ell-1)\varepsilon(1-\cos x).
\]
As $1-\ell<0$, this bounds $u(x,t)$ uniformly in $t$ for each
fixed $x\in(0,\pi]$.

If \eqref{back} held with $\delta=1$, apply it at each $x\in[0,1]$
with $R=2$, past time length $T_0/4$ and top time
$t\in[T_0/2,T_0)$. Writing $h=u^{1-\lambda}$, we have
\[
 \frac{h_{xx}}{(1-\lambda)h}
 =\frac{u_{xx}}u-\lambda\frac{u_x^2}{u^2}
 =(\log u)_t-u^q-\lambda|\nabla\log u|^2 .
\]
Thus $h_{xx}\ge-C h$ on $[0,1]$ uniformly in $t$. Since
$h_x(0,t)=0$ and $h(x,t)\le h(0,t)$, we have
\begin{align*}
 h(x,t)-h(0,t)
   &=\int_0^x(x-y)h_{xx}(y,t)\dd y\\
   &\ge-C h(0,t)\int_0^x(x-y)\dd y
    =-\tfrac12 Cx^2 h(0,t) .
\end{align*}
Fix $0<x\le1$ with $Cx^2\le1$. Then $h(x,t)\ge h(0,t)/2$,
contradicting the bound just proved.
\end{proof}

\section{Extension to RCD spaces}\label{sec:rcd}

We now prove Theorem~\ref{nonsmooth}. Two issues arise in passing to
weak solutions. The spatial Bochner inequality applies at almost
every time, whereas we need the estimate at a prescribed time.
Also, the variation in Section~\ref{sec:back} is defined by an
ordinary differential equation at each point. To differentiate
its Dirichlet energy we must control its spatial weak gradient up
to the terminal time.

\subsection{Weak solutions}\label{proof:weak}
Let $(X,\mathrm d_X,\mu)$ be as in Theorem~\ref{nonsmooth}. We use
only properties valid under the reduced condition $\RCD^*(-K,N)$.
As in \eqref{dimension},
we choose an auxiliary dimension $d$ with
$\max\{N,2,2/q\}<d<2+4/q$. When
$N<2$ we may first increase $N$ to $2$, since neither $\pS(N)$ nor
the range of $d$ changes. We thus assume $N\ge2$. Replacing
$\mathrm d_X$ by $r^{-1}\mathrm d_X$ multiplies the Laplacian by $r^2$
and changes the curvature bound to $-Kr^2$. Hence \eqref{scaling}
still applies, with the measure unchanged.

Write $|Df|$ for the minimal weak upper gradient and $\Gamma(f,g)$
for the polarization of $\Gamma(f)=|Df|^2$. When the Laplacian
has a density, our sign convention is
\[
           \int\varphi\,\Delta f=-\int\Gamma(f,\varphi)
\]
for compactly supported tests. We use the chain and product rules
for the quadratic Cheeger energy \cite{AH,Gigli,ZZ}. For an open set
$\Omega$, $W^{1,2}_0(\Omega)$ is the closure in $W^{1,2}(\Omega)$
of the compactly supported Lipschitz functions on $\Omega$.

\begin{definition}\label{weak}
Let $I$ be a time interval. A nonnegative locally bounded weak
solution of \eqref{LE} on $\Omega\times I$ is a nonnegative function
\[
 u\in L^\infty_{\rm loc}(\Omega\times I)
       \cap L^2_{\rm loc}(I^\circ;W^{1,2}_{\rm loc}(\Omega))
\]
satisfying
\begin{equation}\label{weakid}
 \iint\big[-u\varphi_t+\Gamma(u,\varphi)-u^p\varphi\big]=0
\end{equation}
for finite sums of products of compactly supported Lipschitz
functions in $\Omega$ and smooth compactly supported functions in
$I^\circ$. If $I$ contains its right endpoint, local essential
bounds are required up to that time. At times $t>\inf I$ we always
use the continuous representative of Lemma~\ref{regularity},
including its left trace at an included terminal time. Positivity
means strict positivity of this representative.
\end{definition}

Appendix~\ref{app:heat} gives \eqref{comparison}, \eqref{cutoff}
and the local heat estimates used in the smooth proof. In
particular the volume comparison holds with the same $d$ as
in \eqref{dimension}. This is needed both for the positive
exponent in the doubling argument after \eqref{cost} and for
the decay in \eqref{init}.

By Lemma~\ref{regularity}, on smaller cylinders up to the terminal time,
\[
 \Delta u(\cdot,t)=u_t(\cdot,t)-u(\cdot,t)^p
 \quad\text{weakly in space for every }t.
\]
The additional condition $\Delta u(\cdot,t)\in W^{1,2}_{\rm loc}$
needed for \eqref{weakboch} holds for almost every $t$.
We perform the Bochner calculations on these slices and use
Lemma~\ref{slicetrace} to recover the gradient bound on every slice.

\subsection{The elliptic estimate and time dissipation}\label{proof:rcdamp}
For a nonnegative weak solution set $W=1+u$ and choose
$h'(W)=W^{-d\theta}$ with $\theta$ as in \eqref{parameters}.
By Appendix~\ref{app:energy},
$\Gamma(u)\in W^{1,2}\cap L^\infty$ locally at almost every time.
On such a slice,
\[
 \Delta h=h'(W)(u_t-u^p)+h''(W)\Gamma(u)
              \in W^{1,2}_{\rm loc}\cap L^\infty_{\rm loc}.
\]
The test $\Psi=\phi^kW^{2(d-1)\theta}$ is nonnegative and compactly supported.
It has bounded Laplacian by the product rule and \eqref{cutoff}.
Consequently the two integrations by parts in the proof of
Lemma~\ref{slice} take the form
\begin{align*}
 -\int\Gamma(\Gamma(h),\Psi)&=\int\Gamma(h)\Delta\Psi,\\
 \int\Psi\Gamma(h,\Delta h)
   &=\int\Gamma(h,\Psi\Delta h)-\int\Delta h\,\Gamma(h,\Psi)\\
   &=-\int\Psi(\Delta h)^2-\int\Delta h\,\Gamma(h,\Psi).
\end{align*}
In the first line we may multiply $\Gamma(h)$ by a cutoff equal
to one near the support of $\Psi$. In the last line
$\Psi\Delta h\in W^{1,2}_0$ is an admissible test. Substitution
in \eqref{weakboch} gives \eqref{iboch}. All remaining steps up
to \eqref{weighted} use only the first order calculus and the
equation for $\Delta u$.

For Lemma~\ref{energy} take $\zeta(x,t)=\phi(x)\psi(t)$ as before.
We use the two tests $\zeta^k u_t$
and $\zeta^{k-2}u$ in \eqref{spatialtest}. Both belong to
$L^2_tW^{1,2}_0$ by Lemma~\ref{regularity}. In the first test
the reaction and gradient terms combine by \eqref{chain} as
\begin{align*}
 \iint\zeta^k\big[u^p u_t-\Gamma(u,u_t)\big]
 &=\iint\zeta^k\partial_t
    \left(\frac{u^{p+1}}{p+1}-\frac{\Gamma(u)}2\right)\\
 &=\iint(\zeta^k)_t
    \left(\frac{\Gamma(u)}2-\frac{u^{p+1}}{p+1}\right).
\end{align*}
There are no endpoint terms. The second test uses
$u u_t=\tfrac12\partial_t(u^2)$ in the same way.
This proves the time dissipation estimate. The mean value
inequality \eqref{mean} applies at the top by continuity, giving
\eqref{cost} as in Section~\ref{sec:inner}. Since $X$ is proper,
the maximum in the doubling argument is attained. This proves
\eqref{amp} for nonnegative weak solutions and hence the Liouville
theorem for eternal solutions (Corollary~\ref{eternal}).

\subsection{The differential inequality and the gradient bounds}\label{proof:rcdgrad}
Assume now that $u>0$. On each compact subcylinder the continuous
representative has a positive minimum, so Appendix~\ref{app:energy}
applies to $v=\log u$. Keeping the notation of Subsection~\ref{proof:inner},
we have
\[
 Pv=A=\Gamma(v)+u^q,\qquad F_c=cA-v_t .
\]
Differentiating in time and using \eqref{chain} gives
\[
 Pv_t=2\Gamma(v,v_t)+qu^qv_t .
\]
For the spatial part we use \eqref{weakboch} on almost every
slice. Together with the chain rule for $u^q=e^{qv}$, this gives
\begin{align*}
 P\Gamma(v)&\le 2\Gamma(v,v_t-\Delta v)
            +2K\Gamma(v)-\tfrac2d(\Delta v)^2,\\
 P(u^q)&=qu^q A-q^2u^q\Gamma(v).
\end{align*}
Since $v_t-\Delta v=A$, the two gradient pairings in $PF_c$
combine into $2\Gamma(v,F_c)$. Thus \eqref{boch} holds weakly,
with $\cL F_c=PF_c-2\Gamma(v,F_c)$. Moreover,
Lemma~\ref{regularity} and Appendix~\ref{app:energy} give locally
\[
 F_c\in L^\infty\cap H^1_t L^2_x\cap L^2_t W^{1,2}_x .
\]

\smallskip
\noindent\emph{Truncation and iteration.}
As in Lemma~\ref{iteration}, rescale to $r=1$ and suppose that
on $\{F_c>0\}$ we have
\[
 PF_c-2\Gamma(v,F_c)\le-\gamma(F_c^2+A^2)+C_{\rm e} .
\]
Choose $C_0>0$ with $\gamma C_0^2\ge C_{\rm e}$. We claim that
$w=(F_c-C_0)_+$ satisfies
\[
 Pw\le 2\Gamma(v,w)-\tfrac{\gamma}2\big(w^2+\Gamma(v)w\big).
\]
To justify the truncation, approximate the positive part by a smooth
convex function $\chi_\varepsilon$ whose derivative increases
from zero to one on $[0,\varepsilon]$ and is constant outside.
For a nonnegative bounded Sobolev test $\varphi$ of compact
support use $\varphi\,\chi_\varepsilon'(F_c-C_0)$ as test.
The spatial term on the left becomes
\begin{align*}
 \Gamma(F_c,\varphi\,\chi_\varepsilon'(F_c-C_0))
 &=\Gamma(\chi_\varepsilon(F_c-C_0),\varphi)\\
 &\quad+\varphi\,\chi_\varepsilon''(F_c-C_0)\Gamma(F_c).
\end{align*}
We discard the nonnegative last term. The time derivative and
drift obey the first order chain rule. By dominated convergence
and locality,
\[
 \Gamma((F_c-C_0)_+,\varphi)
 =\mathbf 1_{\{F_c>C_0\}}\,\Gamma(F_c,\varphi)
 \quad\text{almost everywhere}.
\]
On $\{F_c>C_0\}$ we have $\gamma F_c^2-C_{\rm e}\ge\gamma w^2$
and $2\Gamma(v)w\le A^2+w^2$. This proves the claim, which is
the weak form of \eqref{kato}. Local boundedness
allows the power tests of Lemma~\ref{iteration} in the inequality
version of \eqref{spatialtest}. The $H^1_tL^2_x$ chain rule
justifies integration in time. The iteration therefore gives
$F_c\le C_*$ almost everywhere on the smaller backward cylinder.

\smallskip
\noindent\emph{The bound at the top.}
To recover a prescribed slice, write the last inequality as
\[
                 |Dv|^2\le \frac{C_*+v_t}{c}-u^q .
\]
The right hand side is continuous by Lemma~\ref{regularity},
and $v$ is continuous in time with values in $W^{1,2}$ on
smaller balls. In particular \eqref{trace} identifies the
$L^1$ trace of $\Gamma(v)$ at $t$ with $\Gamma(v(\cdot,t))$.
Lemma~\ref{slicetrace} now gives the inequality for $|Dv|^2$
almost everywhere on each slice and for $(\lip v)^2$ at every
point, including at the top.

For \eqref{inner} take $c=\lambda$. The bound on $u^q$ in
\eqref{amp} gives the required differential inequality as in
Subsection~\ref{proof:inner} and controls the extra term
$(1-\lambda)u^q$ after iteration. For \eqref{back}, assume for now
that \eqref{seed} holds. The square completion in \eqref{gain}
then starts the iteration for small $c$. At each step of
the improvement from $c$ to
$c'$ in Subsection~\ref{proof:reduction} one needs the previous bound on
a whole cylinder. Apply the slope estimate with each point as
the top center of a smaller cylinder. Since $v$ is locally
Lipschitz on each slice, $|Dv|\le\lip v$ almost everywhere
there. Fubini's theorem gives the required space-time bound
for $F_c$, so the next iteration applies.

\subsection{The lower bound for the time derivative}\label{rcd:growth}
It remains to prove \eqref{seed}. We follow the normalization in
Subsection~\ref{proof:normalization}, using \eqref{regbound} in place of
\eqref{localder}. We give the details of the two comparisons and
of the use of the backward equation as a spatial test.

\smallskip
\noindent\emph{Comparison up to time zero.}
In the rescaled metric we have $u(o,0)=1$,
$KL^2\le1/256$ and
\[
 u(y,-\tau)^q\le A_0/\tau,\qquad
 y\in B_{3L}(o),\quad 0<\tau\le2L^2 .
\]
As in Lemma~\ref{topbound}, rescale once more by $0<r\le1$ and
write $w(x,t)=r^{2/q}u(x,r^2t)$ in the new metric.
We need a bound on $w$ up to time zero from smallness at time
$-1$. For $\rho=\mathrm d_X(o,\cdot)$ in this metric, put
\[
 \omega=w^{-q/2},\qquad
 \varphi=2\ell-4\ell\rho^2/D^2+\ell\sqrt{-t}
             \quad\text{on }B_D\times[-1,0].
\]
Choose $\ell,D$ as in Lemma~\ref{topbound}, with $N$ in place of
$n$. We claim that if $w(\cdot,-1)\le(3\ell)^{-2/q}$ on $B_D$,
then $\omega\ge\varphi$, and hence $w\le\ell^{-2/q}<1$ on
$Q^-_{1/2}$. The chain rule gives \eqref{length}, and the estimate
for $P\varphi$ uses only the weak bound $\Delta\rho^2\le C_N$.
Subtracting the two relations gives, for $F=\varphi-\omega$,
\[
 PF\le -\frac{1+2/q}{\omega}\Gamma(\varphi+\omega,F).
\]
On $[-1,-h]$, $h>0$, positivity and Lemma~\ref{regularity}
give a finite bound $C_h$ for $(1+2/q)|D(\varphi+\omega)|/\omega$.
Since $F_+$ vanishes in an outer annulus, testing by $F_+$ gives
\begin{align*}
 \frac12\frac{\mathrm d}{\mathrm dt}\int F_+^2+\int |DF_+|^2
 &\le C_h\int F_+|DF_+|\\
 &\le \frac12\int|DF_+|^2+\frac{C_h^2}2\int F_+^2 .
\end{align*}
By the initial smallness assumption, $F_+=0$ at time $-1$. Thus
$F_+=0$ on each such interval by Gronwall's inequality. Continuity
gives the assertion at zero without a uniform bound for $C_h$.
To verify the initial smallness, use the Harnack comparison of
Appendix~\ref{app:heat} to get
\[
 \sup_{B_D} w(\cdot,-1)\le C_Dm_0,\qquad
 m_0=\inf_{B_D}w(\cdot,-1/2).
\]
On $B_D\times[-1/2,0]$ compare $w$ with the heat subsolution
\[
 m_0\left[1-\frac{\rho^2+C_N(t+1/2)}{D^2}\right].
\]
The positive part of this subsolution minus $w$ has compact
spatial support since $w$ has a positive minimum on the closed
cylinder and the subsolution is nonpositive at the lateral boundary.
Testing by this positive part yields $w(o,0)\ge m_0/2$.
Thus $\sup_{B_D}w(\cdot,-1)\le 2C_Dr^{2/q}$, as needed in
\eqref{propagate}. Fixing $r$ sufficiently small and undoing
the scaling proves Lemma~\ref{topbound} in the present setting.

\smallskip
\noindent\emph{Localization of the variation.}
Return to the normalization \eqref{norm}, with $|B_1(o)|=1$.
Fix $0<h<1$ and set $R_L=\sqrt L\log L$,
$\Omega=B_{R_L}(o)$. As in Subsection~\ref{proof:variation},
we estimate the negative part of $B=u_t-\eta f(u)$ on
$\Omega\times[-L,-h]$, where $f(s)=(s_+)^p$. There,
differentiating \eqref{weakid} in time gives $Pu_t=f'(u)u_t$.
Since $u$ is bounded away from zero there,
\[
 P(f(u))=f'(u)f(u)-f''(u)\Gamma(u)
\]
also for $1<p<2$. This proves the first identity in
\eqref{evolB}, and convex approximation of the negative part
gives the inequality for $B_-$.

For $\rho=\mathrm d_X(o,\cdot)$ and $\tau=-t$ recall the barrier
\[
 J=C_h(L/\tau)^\alpha
       \exp\left(\frac{\rho^2}{8\tau}-\frac{(\log L)^2}{64}\right),
 \qquad \alpha=pA_0+C_N/8,\qquad \widehat B=B+J .
\]
For large $L$, $KR_L^2\le1$. At each time, test
$\Delta\rho^2\le C_N$ by $J\varphi/(8\tau)$ for a nonnegative
compactly supported Sobolev test $\varphi$. The product rule gives
\begin{align*}
 -\int\Gamma(J,\varphi)
 &=-\int\Gamma\left(\rho^2,\frac{J\varphi}{8\tau}\right)
     +\int\frac{J\varphi}{64\tau^2}\Gamma(\rho^2)\\
 &\le\int J\varphi\left(\frac{C_N}{8\tau}
                  +\frac{\rho^2}{16\tau^2}\right),
\end{align*}
since $\Gamma(\rho^2)\le4\rho^2$. Differentiating $J$ in time yields
\[
 PJ\ge J\left(\frac{\alpha-C_N/8}{\tau}
             +\frac{\rho^2}{16\tau^2}\right)\ge f'(u)J .
\]
Thus $P\widehat B\ge f'(u)\widehat B$ weakly. The bound
\eqref{past} follows from \eqref{regbound} as in the smooth case,
so the same choice of $C_h$ gives $\widehat B\ge0$ on
$\Omega\setminus B_{R_L/2}$. On the fixed cylinder
$\widehat B\in L^2_tW^{1,2}_x\cap H^1_tL^2_x$ by
Lemma~\ref{regularity}.

\smallskip
\noindent\emph{The backward equation and its terminal trace.}
At each spatial point we solve
\[
 z_t=\min\{\widehat B,z/\varepsilon\},\qquad z(\cdot,-h)=0 .
\]
To conclude that the terminal Dirichlet energy vanishes we need
the terminal condition in $W^{1,2}_0(\Omega)$. We first solve
the equation in reversed time $s=-h-t\in[0,L-h]$.
Starting from $z_0=0$, put
\[
 z_{i+1}(s)=\int_0^s
       \max\{-\widehat B(-h-\xi),-z_i(\xi)/\varepsilon\}\dd\xi .
\]
Every iterate vanishes outside $\overline B_{R_L/2}$ by
\eqref{bhat}. Since the maximum is $1/\varepsilon$-Lipschitz
in $z_i$, successive integration gives
\[
 \sup_{0\le \xi\le s}\norm{z_{i+1}(\xi)-z_i(\xi)}_2
 \le\frac{(s/\varepsilon)^i}{i!}
       \sup_{0\le \xi\le s}\norm{z_1(\xi)}_2 .
\]
Thus the iterates converge in $C_sL^2_x$ to $z(\cdot,-h-s)$.
The weak gradient of a maximum agrees almost everywhere with
the gradient of the active function. Consequently
\begin{align*}
 \norm{|Dz_{i+1}(s)|}_2
 &\le\int_0^s\left(\norm{|D\widehat B(-h-\xi)|}_2+
              \varepsilon^{-1}\norm{|Dz_i(\xi)|}_2\right)\dd\xi\\
 &\le\sum_{k=0}^i\frac{(s/\varepsilon)^k}{k!}
                \int_0^s\norm{|D\widehat B(-h-\xi)|}_2\dd\xi .
\end{align*}
For fixed $\varepsilon,L,h$ the bound is uniform in $i$.
Weak compactness gives $z\in L^2_tW^{1,2}_0(\Omega)$.
The same rule applied to the minimum in \eqref{reverse} gives
$z_t\in L^2_tW^{1,2}_0(\Omega)$, since $z_t$ also vanishes in
the outer annulus. Thus
\[
 z\in H^1((-L,-h);W^{1,2}_0(\Omega))
       \subset C([-L,-h];W^{1,2}_0(\Omega)).
\]
The terminal trace agrees with the zero $L^2$ trace. In particular,
$\int_\Omega\Gamma(z(\cdot,-h))=0$.

\smallskip
\noindent\emph{The dissipation estimate.}
With $\tau=-t$, the modified energy of Subsection~\ref{proof:variation}
takes the form
\[
 \begin{aligned}
 \cE(t)&=\int_\Omega\left\{-\widehat Bz-\tfrac12\Gamma(z)
                 +\cR(u,z)-\frac{z^2}{8\tau}\right\},\\
 \cR(u,z)&=G(u-z)-G(u)+u^pz,\qquad
 G(s)=\frac{(s_+)^{p+1}}{p+1}.
 \end{aligned}
\]
The terminal trace just proved gives $\cE(-h)=0$. To estimate
$\cE'$ we must first justify the use of $z$ as a test function.
Scalar comparison gives $z\ge0$, and then \eqref{reverse} gives
$z_t\ge-\widehat B_-$. Hence
\[
       0\le z(x,t)\le\int_t^{-h}\widehat B_-(x,\xi)\dd\xi .
\]
We may therefore use $z$ as a bounded nonnegative test in
\eqref{bhat}. The Hilbert space chain rule yields
\[
 \frac12\frac{\mathrm d}{\mathrm dt}\int_\Omega\Gamma(z)
                 =\int_\Omega\Gamma(z,z_t).
\]
All other terms of $\cE$ are absolutely continuous by the product
and chain rules. Combining the differentiated Dirichlet term with
the test of \eqref{bhat} gives
\[
 -\int_\Omega\big[\widehat B_tz+\Gamma(z,z_t)\big]
 \le\int_\Omega\big[\Gamma(z,\mathcal Q)-f'(u)\widehat Bz\big].
\]
Here $\mathcal Q=\widehat B-z_t=(\widehat B-z/\varepsilon)_+$ need not vanish near the lateral
boundary. To control its gradient term we use locality, which gives
\begin{align*}
 \Gamma(z,\mathcal Q)
 &=\mathbf 1_{\{\mathcal Q>0\}}\big(\Gamma(z,\widehat B)
                               -\varepsilon^{-1}\Gamma(z)\big)\\
 &=\mathbf 1_{\{\mathcal Q>0\}}
       \left(\tfrac{\varepsilon}{4}\Gamma(\widehat B)
             -\varepsilon^{-1}\Gamma(z-\tfrac{\varepsilon}2\widehat B)\right)
 \le\tfrac{\varepsilon}{4}\Gamma(\widehat B).
\end{align*}
For the reaction terms, $\cR_u+\cR_z=f'(u)z$ cancels the
coefficient of $\widehat B$. More precisely,
\begin{align*}
 -f'(u)z\widehat B+\cR_u u_t+\cR_z z_t
 &=(\eta f(u)-J)\cR_u-\cR_z\mathcal Q\\
 &\le\eta C_p A_0^2 z^2/\tau^2
\end{align*}
by \eqref{remainder} and \eqref{typeI}. As in \eqref{diffE},
combining the time derivative of the correction with
$-\widehat Bz_t$ gives
\[
 -\widehat Bz_t-\partial_t\left(\frac{z^2}{8\tau}\right)
 \le -\frac34(\widehat B_-)^2-\frac{z^2}{16\tau^2}.
\]
Taking $\eta C_p A_0^2\le1/32$ absorbs the preceding error.
Integration from $-L$ to $-h$ now gives
\[
 \frac34\int_{-L}^{-h}\!\int_\Omega(\widehat B_-)^2
 \le\cE(-L)+\frac{\varepsilon}4
                  \int_{-L}^{-h}\!\int_\Omega\Gamma(\widehat B).
\]
The integral on the right is finite and independent of
$\varepsilon$. The exponential dependence on $1/\varepsilon$
in the bound for the iterates does not enter this inequality.
The initial energy satisfies $\cE(-L)\le C L^{-\kappa}(\log L)^d$
by \eqref{init}, where $\kappa=1+2/q-d/2>0$. First let
$\varepsilon\downarrow0$.
Then, for $r=r_0/4$ as in Subsection~\ref{proof:growth},
\eqref{barrier} and the uniform bound for $B_-$ on $Q^-_{2r}$
give
\[
 \limsup_{L\to\infty}\iint_{Q^-_{2r}}(B_-)^2\le Ch
                         \qquad(0<h<4r^2).
\]
Letting $h\downarrow0$ and applying \eqref{mean} to the continuous
subsolution $B_-$ gives $B_-(o,0)\to0$. This proves \eqref{seed}
and hence \eqref{back}. Both converse implications in
Theorems~\ref{interior} and~\ref{terminal} apply to positive weak
solutions by the continuity of $u$ and $u_t$ in Lemma~\ref{regularity}.

\subsection{Ancient solutions}\label{proof:rcdancient}
Let $K=0$ and let $u$ be a positive ancient solution.
In \eqref{back} first let the radius and the length of the past
interval tend to infinity, then let $\lambda,\delta\uparrow1$.
The slope estimate gives $u_t\ge u^p$ everywhere. Since
$|D\log u|\le\lip\log u$ almost everywhere on each slice,
the slice equation also gives
\[
             \Delta u=u_t-u^p\ge\frac{\Gamma(u)}{u}\ge0
            \quad\text{weakly at every time}.
\]
Fix $b<T$. Integrating $\partial_t(u^{-q})\le-q$ gives
$u\le U_T<U_b$ for $t<b$, where $U_b(t)=[q(b-t)]^{-1/q}$.
Thus $W_b=U_b-u$ is bounded away from
zero on every compact time interval in $(-\infty,b)$, and
Appendix~\ref{app:energy} applies to $\psi=\log W_b$.

With $a=(U_b^p-u^p)/W_b$ as in Subsection~\ref{proof:ancient}, we have
\[
 P\psi=\Gamma(\psi)+a,\qquad
 \Delta\psi=-\Delta u/W_b-\Gamma(\psi)\le-\Gamma(\psi).
\]
Since $a$ is increasing in $u$,
\[
 \Gamma(\psi,a)=-a_u\Gamma(u)/W_b\le0 .
\]
By \eqref{weakboch} and \eqref{chain} the product rule gives
\begin{align*}
 P(W_b\Gamma(\psi))
 &\le aW_b\Gamma(\psi)-\tfrac2d W_b\Gamma(\psi)^2\\
 &\quad+2W_b\Gamma(\psi,\Gamma(\psi))-2\Gamma(W_b,\Gamma(\psi)).
\end{align*}
The last two terms cancel since $W_b\Gamma(\psi,\cdot)=\Gamma(W_b,\cdot)$.
Since $a\le pU_b^q=p/[q(b-t)]$, the time weight in
$\mathcal Z=(b-t)^{p/q}W_b\Gamma(\psi)$ gives
\begin{align*}
 P\mathcal Z
 &\le\left(a-\frac p{q(b-t)}\right)\mathcal Z
           -\frac{2\mathcal Z^2}{d(b-t)^{p/q}W_b}\\
 &\le-\frac{2q^{1/q}}{d(b-t)}\mathcal Z^2 ,
\end{align*}
where we used $(b-t)^{p/q}W_b\le (b-t)^{p/q}U_b=q^{-1/q}(b-t)$.
This is the weak form of \eqref{rigid}.

On $[a_0,t_0]\subset(-\infty,b)$ the bound on $\mathcal Z$
is uniform in space by \eqref{regbound} and the positive lower
bound on $W_b$. As in Subsection~\ref{proof:ancient}, use
\[
 y(t)=\left[c\log\frac{b-a_0}{b-t}\right]^{-1},\qquad
 \Phi=\frac{C_1}{R^2}\big[\rho^2+C_N(t-a_0)\big],
\]
where $c=2q^{1/q}/d$ and $\rho=\mathrm d_X(o,\cdot)$. Take $C_N$ as in \eqref{comparison}
and $C_1$ large enough, independently of $R$, that
$\Phi\ge\mathcal Z$ on $B_R(o)\setminus B_{R/2}(o)$.
The function $(\mathcal Z-y-\Phi)_+$ then vanishes in the outer
annulus. The regularity of $\Gamma(\psi)$ proved in
Appendix~\ref{app:energy} allows us to test the comparison by
this positive part, obtaining
\[
 \frac12\frac{\mathrm d}{\mathrm dt}\int(\mathcal Z-y-\Phi)_+^2
 \le -\frac{c}{b-t}\int(\mathcal Z^2-y^2)(\mathcal Z-y-\Phi)_+
 \le 0 .
\]
The integral on the left vanishes initially if we start close
enough to $a_0$. By \eqref{trace} the comparison holds at $t_0$
with $\Gamma(\psi(\cdot,t_0))$. Taking $R\to\infty$ and then
$a_0\to-\infty$ gives $|Du(\cdot,t_0)|=0$ almost everywhere.
The local Poincar\'e inequality, continuity and connectedness give
spatial constancy. Equation \eqref{LE} then reduces to $u_t=u^p$.

Finally, if a nonnegative solution has a zero at time $a_0$,
the local Harnack inequality and continuity imply vanishing up
to that time. For $a_0<t_0<T$, let $M_1$ be the uniform bound
from \eqref{amp} on $X\times[a_0,t_0]$. Then
\[
 P\big(e^{-M_1^q(t-a_0)}u\big)
   = e^{-M_1^q(t-a_0)}(u^q-M_1^q)u\le0 .
\]
Comparison with $\Phi$ using a compactly supported positive part,
followed by $R\to\infty$, proves vanishing up to $t_0$.
This completes the proof of Theorem~\ref{nonsmooth}.\qed\par

\appendix
\section{Local regularity and time traces on RCD spaces}\label{app:reg}

We work under the geometric assumptions of Section~\ref{sec:rcd}.
The weak equation is tested in the interior of the time interval,
whereas the estimates in Theorem~\ref{nonsmooth} are asserted at a
prescribed time, possibly the terminal time. We first obtain continuous
representatives of $u$ and $u_t$ up to this time. We then identify
the time trace of $\Gamma(u)$ with the energy density of the trace
of $u$. This will allow us to pass from a gradient bound almost
everywhere in space-time to a bound on each time slice.

\subsection{Local geometry and the heat equation}\label{app:heat}
The space $X$ is proper and geodesic. It satisfies the local
Poincar\'e inequality and the Sobolev-to-Lipschitz property. The
intrinsic distance of the Dirichlet form $\int\Gamma(f,g)$ is
$\mathrm d_X$, see \cite[Section~2]{AH} and \cite[Section~2]{ZZ}.

\smallskip
\noindent\emph{Volume comparison and cutoffs.}
The powers of the radius in \eqref{cost} and \eqref{init} require
the volume estimate in \eqref{comparison} with the same $d$ as in
\eqref{dimension}. To check this, suppose $0<s\le r$ and
$Kr^2\le K_0$. Apply the Brunn--Minkowski inequality
\cite[Proposition~3.4 and Theorem~3.17]{EKS} to $B_{s/4}(x)$ and
$B_r(x)$ at time $t=s/(2r)$. For any geodesic $\gamma$ between
these balls, parametrized at constant speed on $[0,1]$, we have
\[
 \mathrm d_X(x,\gamma(t))
 \le \mathrm d_X(x,\gamma(0))+t\,\mathrm d_X(\gamma(0),\gamma(1))
 \le s/4+t(r+s/4)\le 7s/8 .
\]
Thus all intermediate points lie in $B_s(x)$. Keeping only the
contribution of the second ball and bounding the lengths of the
geodesics by $r+s/4$ gives
\[
 \mu(B_s(x))^{1/N}
 \ge \frac{\sinh(ta)}{\sinh a}\,\mu(B_r(x))^{1/N},
 \qquad a=\sqrt{K/N}\,(r+s/4).
\]
Here the ratio is decreasing in $a$ and equals $t$ at zero.
Since $\sinh(ta)\ge ta$ and $a$ is bounded in terms of $N,K_0$,
\[
 \frac{\mu(B_s(x))}{\mu(B_r(x))}
 \ge \left(t\,\frac{a}{\sinh a}\right)^N
 \ge c(N,K_0)(s/r)^N\ge c(N,K_0)(s/r)^d .
\]

For $\rho=\mathrm d_X(x,\cdot)$ the Laplacian comparison for
$\rho^2/2$ in \cite[Corollary~5.15 and Remark~5.17]{Gigli} gives
\[
       -\int\Gamma(\rho^2,\varphi)\le C\int\varphi
       \qquad (0\le\varphi\in W^{1,2}_0(B_r)).
\]
We have extended the inequality from Lipschitz tests by density
and truncation. Since $\rho$ is $1$-Lipschitz,
$\Gamma(\rho^2)=4\rho^2\Gamma(\rho)\le4\rho^2$.
Scaling to a unit ball and applying \cite[Lemma~3.1]{MN} gives
the cutoffs in \eqref{cutoff}. Multiplying $\mu$ by a positive
constant leaves these estimates unchanged.

\smallskip
\noindent\emph{Weak equations and admissible tests.}
For bounded $Kr^2$ the doubling and Poincar\'e inequalities hold
on each fixed enlargement of $B_r$, with constants depending only
on $N$, the enlargement and the bound for $Kr^2$. We apply
\cite[Theorems~4.4, 4.6 and~4.13]{LS} to the symmetric, strongly
local, time independent form $\int\Gamma(f,g)$. This gives the
normalized Sobolev inequality of Lemma~\ref{iteration}, the mean
value inequality \eqref{mean} and the parabolic Harnack inequality
for nonnegative caloric functions. We explain the weak formulation
used in these applications.

Fix a ball $B$ compactly contained in the spatial domain. By density
we may use spatial tests in $W^{1,2}_0(B)$ in \eqref{weakid}.
Suppose $Pv=g$ on a cylinder over $B$, with $v\in L^2_tW^{1,2}(B)$
and $g\in L^2$. For a fixed $\phi\in W^{1,2}_0(B)$ we have, for
almost every pair $s<t$,
\begin{equation}\label{timeweak}
 \int_B v(t)\phi-\int_B v(s)\phi
   =\int_s^t\!\int_B\big(g\phi-\Gamma(v,\phi)\big).
\end{equation}
Indeed, the integrand after spatial integration is the
distributional derivative of $\int_B v\phi$. If $Pv\le g$ and
$\phi\ge0$, then for a fixed interior time $a$ the function
\[
 t\longmapsto\int_B v(t)\phi
     -\int_a^t\!\int_B\big(g\phi-\Gamma(v,\phi)\big)
\]
has nonpositive distributional derivative. Its nonincreasing
representative gives the corresponding inequality in \eqref{timeweak}.

If $v\in C_tL^2(B)$, these relations hold for every $s<t$ by
continuity. This gives the formulation of \cite[Definitions~3.1,
3.2 and Remark~3.3]{LS}. In fact, extending by zero outside $B$
gives continuity with values in $L^2(X)$. For the local spatial
energy condition, multiply $v$ by a cutoff supported in $B$ and
equal to one on the smaller ball in question.

If also $v_t\in L^2$, differentiation of \eqref{timeweak} gives,
for almost every $t$,
\begin{equation}\label{spatialtest}
 \int_B v_t\phi+\int_B\Gamma(v,\phi)=\int_B g\phi
       \qquad\text{for every }\phi\in W^{1,2}_0(B).
\end{equation}
To choose the exceptional set independently of $\phi$, first use a
countable dense family and then continuity in the spatial Sobolev
norm. This permits time-dependent tests in $L^2_t W^{1,2}_0(B)$
after integration in time. The same argument with a dense family
in the nonnegative cone applies to inequalities whose two sides
are continuous in the test function for the Sobolev norm.

\smallskip
\noindent\emph{The mean value estimate at the terminal time.}
Let $w\ge0$ satisfy $Pw\le A_*r^{-2}w$ on $Q^-_{2r}(x,t_0)$. Then
\[
 P\big(e^{-A_*(t-t_0+4r^2)/r^2}w\big)
 =e^{-A_*(t-t_0+4r^2)/r^2}(Pw-A_*r^{-2}w)\le0 .
\]
The exponential lies between $e^{-4A_*}$ and $1$.
In \cite[Section~3.3 and Theorem~4.6]{LS} take the ball of radius
$2r$, time center $t_0-2r^2$, $\tau=1/2$, $\delta=1/2$,
$\delta'=3/4$ and exponent two. The smaller time interval is
\[
  (t_0-3r^2,\,t_0-2r^2+4\tau' r^2),\qquad 0<\tau'<1/2 .
\]
The constant is independent of $\tau'$. Enlarge the domain of
integration on the right to $Q^-_{2r}$ and let $\tau'\uparrow1/2$.
This proves \eqref{mean}. For continuous $w$ the bound at $t_0$
follows by taking the left limit, without extending $w$ past $t_0$.

\smallskip
\noindent\emph{Removing a bounded source.}
On a finite cylinder over $B$ with initial time $a$, let $z$ solve
$Pz=g$ with zero initial and lateral data. For bounded $g$, the
Dirichlet heat semigroup $H^B$ of $W^{1,2}_0(B)$ gives
\[
 z(t)=\int_a^t H^B_{t-s}g(s)\dd s,\qquad
 \norm{z(t)}_\infty\le(t-a)\norm{g}_\infty .
\]
The bound follows from the sub-Markov property. The integral
defines a weak solution in $C_tL^2(B)\cap L^2_tW^{1,2}_0(B)$
with zero initial trace. Indeed, for regular approximations of the
source the test by $z$ gives
\[
 \tfrac12\norm{z(t)}_2^2+\int_a^t\!\int_B |Dz|^2
 =\int_a^t\!\int_B gz
 \le \tfrac12\int_a^t\!\int_B(g^2+z^2).
\]
The same estimate for differences and Gronwall's inequality allow
passage to the limit for approximations in $L^2$.

Now suppose $w\ge0$ is a bounded solution of $Pw=Vw$, $0\le V\le A_*$,
with $w\in C_tL^2(B)\cap L^2_tW^{1,2}(B)$. Take $g=Vw$ above.
Then $z\ge0$ and $w-z$ is caloric. We claim that
\[
                e^{-A_*(t-a)}w\le w-z\le w .
\]
For the lower bound put $b=e^{-A_*(t-a)}w-(w-z)$. We have
\[
 Pb=e^{-A_*(t-a)}(V-A_*)w\le0,\qquad b(a)=0,\qquad b_+\le z.
\]
The last inequality gives the lateral boundary condition for the
test by $b_+$. Indeed, if $0\le h\le z\in W^{1,2}_0(B)$ and
$h\in W^{1,2}(B)$, approximate $z$ in $W^{1,2}$ by compactly
supported $z_i$. Then $\min\{h,(z_i)_+\}$ have compact support,
are bounded in $W^{1,2}$ and converge to $h$ in $L^2$. Weak closure
gives $h\in W^{1,2}_0(B)$.

To justify the time test, average $b$ and $z$ over $(t-\varepsilon,t)$.
Then $(b^\varepsilon)_+\le z^\varepsilon$ and $Pb^\varepsilon\le0$.
Testing by $(b^\varepsilon)_+$ from $a+\varepsilon$ to $t$ yields
\[
 \int_B (b^\varepsilon)_+^2(t)
 +2\int_{a+\varepsilon}^t\!\int_B |D(b^\varepsilon)_+|^2
 \le \int_B (b^\varepsilon)_+^2(a+\varepsilon).
\]
By $L^2$ continuity the right hand side tends to zero and the first
term tends to $\norm{b_+(t)}_2^2$. This proves the claim without a
regularity assumption on $\partial B$. For earlier and later
subcylinders $Q_-,Q_+$ in the caloric Harnack inequality we obtain
\[
 \esssup_{Q_-} w
 \le e^{A_*(t_1-a)}\esssup_{Q_-}(w-z)
 \le C e^{A_*(t_1-a)}\operatorname*{ess\,inf}_{Q_+}w ,
\]
where $t_1$ is the terminal time. We use this comparison in
Lemma~\ref{topbound} and in the proof of Theorem~\ref{ancient}.

\subsection{Regularity up to the terminal time}

The next lemma supplies the time derivative used both in the
energy argument and in the logarithmic equation. Only local
boundedness of the solution is assumed up to the terminal time.

\begin{lemma}\label{regularity}
Let $u$ be a solution as in Definition~\ref{weak}. On any smaller
cylinder whose closure lies in $\Omega\times I$ and whose bottom
time is strictly greater than $\inf I$, we have
\[
 u\in H^1_t W^{1,2}_x,\qquad
 u_t\in H^1_t L^2_x\cap L^2_t W^{1,2}_x,\qquad
 |Du|,\ u_t\in L^\infty .
\]
The cylinder may share an included terminal time with $I$.
Both $u$ and $u_t$ have continuous representatives up to the top,
where $u_t$ is the left derivative of $u$. At every time on the
smaller cylinder, $\Delta u=u_t-u^p$ in the spatial weak sense.
If $0\le u\le M_*$ on $Q_{2r}^-$, $r^2M_*^q\le A_*$ and $Kr^2\le1$, then
\begin{equation}\label{regbound}
       r\norm{|Du|}_{L^\infty(Q_r^-)}
       +r^2\norm{u_t}_{L^\infty(Q_r^-)}\le C(N,p,A_*)M_* .
\end{equation}
\end{lemma}

\begin{proof}
We first use energy estimates and backward time differences to
obtain the equation for $u_t$. The mean value inequality bounds
$u_t$, and the spatial equation then bounds $|Du|$. Finally,
we use the time traces of $u$ and $u_t$ to prove their joint
continuity up to the terminal time and identify the left derivative.

The case $M_*=0$ is immediate. For $M_*>0$, rescale the distance by
$r^{-1}$ and put $w(x,t)=u(x,t_0+r^2t)/M_*$ with $t_0$ the top time.
On $Q^-_2$ we then have
\[
        0\le w\le1,\qquad Pw=g=aw^p,\qquad a=r^2M_*^q\le A_* .
\]
All the restrictions to smaller cylinders below keep the same
top. The losses of radius can be taken to be fixed fractions of
the margin between $Q^-_2$ and $Q^-_1$.

\smallskip
\noindent\emph{Energy estimates up to time zero.}
For the first two estimates we only use $Pw=g$ with $w,g\in L^2$.
Initially, $|Dw|^2$ is known to be integrable on compact interior
cylinders, which stop strictly below time zero. Choose a space-time
cutoff $0\le\xi\le1$ vanishing near the lateral boundary and the
bottom. Convolve in time with a smooth nonnegative kernel of integral
one supported in $(0,\varepsilon)$. Thus $w^\varepsilon(t)$ uses
only values in $(t-\varepsilon,t)$. On the support of $\xi$ below
the top, \eqref{weakid} and spatial density give
\[
 \int \partial_t w^\varepsilon\,\phi+\int\Gamma(w^\varepsilon,\phi)
      =\int g^\varepsilon\phi
\]
for every spatial test in $W^{1,2}_0$ on the interior ball.
The convolution is smooth in time with values in $W^{1,2}$ there.

Test by $\xi^2w^\varepsilon$. Expanding the two derivatives yields
\begin{align*}
 \tfrac12\frac{\mathrm d}{\mathrm dt}\int \xi^2(w^\varepsilon)^2
       +\int\xi^2|Dw^\varepsilon|^2
 &=\int \xi\xi_t(w^\varepsilon)^2+\int\xi^2g^\varepsilon w^\varepsilon\\
 &\quad -2\int\xi w^\varepsilon\Gamma(\xi,w^\varepsilon).
\end{align*}
The absolute value of the last term is at most
\[
 \tfrac12\int \xi^2 |Dw^\varepsilon|^2
      +2\int |D\xi|^2(w^\varepsilon)^2 .
\]
Using $2g^\varepsilon w^\varepsilon\le(g^\varepsilon)^2+
(w^\varepsilon)^2$, integrate up to $s<0$ and let
$\varepsilon\downarrow0$. We obtain
\begin{equation}\label{cacc}
 \int (\xi^2 w^2)(s)+\iint^s \xi^2|Dw|^2
 \le C\iint^s\big[(|\xi_t|+|D\xi|^2+1)w^2+\xi^2g^2\big]
\end{equation}
for almost every $s$. Indeed, below the top the convolutions
converge in $L^2_tW^{1,2}_x$ on the support of the test and in
$L^2_x$ at Lebesgue times. Taking such $s\uparrow0$ bounds the
spatial energy up to the top.

On a smaller cylinder test the convolved equation by
$\xi^2\partial_t w^\varepsilon$. In this case we obtain
\begin{align*}
 \int \xi^2|\partial_t w^\varepsilon|^2
 +\tfrac12\frac{\mathrm d}{\mathrm dt}\int\xi^2|Dw^\varepsilon|^2
 &=\int\xi\xi_t|Dw^\varepsilon|^2
   +\int \xi^2g^\varepsilon\partial_t w^\varepsilon\\
 &\quad-2\int\xi\partial_t w^\varepsilon\Gamma(\xi,w^\varepsilon).
\end{align*}
Young's inequality gives the pointwise bound
\[
 |\xi\partial_t w^\varepsilon|
    \big(\xi|g^\varepsilon|+2|D\xi||Dw^\varepsilon|\big)
 \le \tfrac12\xi^2|\partial_t w^\varepsilon|^2
    +\xi^2|g^\varepsilon|^2+4|D\xi|^2|Dw^\varepsilon|^2 .
\]
Integrate and drop the nonnegative spatial energy at time $s$ to get
\begin{equation}\label{cacc2}
 \iint^s \xi^2|\partial_t w^\varepsilon|^2
 \le C\iint^s\big[(|\xi_t|+|D\xi|^2)|Dw^\varepsilon|^2
                                      +\xi^2|g^\varepsilon|^2\big].
\end{equation}
By Jensen's inequality the right hand side is controlled by the
integrals of $|Dw|^2$ and $g^2$ on a slightly larger cylinder.
By \eqref{cacc} the bound is uniform as $s\uparrow0$. For fixed
$s$, every weak $L^2$ limit of $\partial_t w^\varepsilon$ agrees
with the distributional derivative $w_t$. Letting $s\uparrow0$
then gives $w_t\in L^2$ up to the top. In particular, for $g=aw^p$,
\[
 \iint_{Q^-_{3/2}} (|Dw|^2+w_t^2)
 \le C\iint_{Q^-_2}(w^2+g^2)\le C(N,p,A_*)|B_2| .
\]

\smallskip
\noindent\emph{The equation for the time derivative.}
Since $w\in H^1_tL^2_x$ locally up to the top, its backward quotients
\[
       w_h(t)=\frac{w(t)-w(t-h)}h
             =\frac1h\int_{t-h}^t w_t(s)\dd s
\]
converge to $w_t$ in $L^2$ on smaller cylinders. Subtracting the
weak equations at times a distance $h$ apart yields
\[
 Pw_h=V_hw_h,\qquad
 V_h=ap\int_0^1\big[(1-s)w(t-h)+s w(t)\big]^{p-1}\dd s .
\]
In particular $0\le V_h\le pA_*$. By \eqref{cacc} with a fixed cutoff,
\[
 \iint \xi^2|Dw_h|^2
 \le C\iint_{\mathrm{supp}\,\xi}(w_h^2+|V_hw_h|^2)
 \le C(1+p^2 A_*^2)\iint_{\mathrm{supp}\,\xi} w_h^2 .
\]
This bound is uniform for small $h$. Along a subsequence,
$V_h\to apw^{p-1}$ almost everywhere. The estimate
\[
 \norm{V_hw_h-apw^{p-1}w_t}_2
 \le pA_*\norm{w_h-w_t}_2+\norm{(V_h-apw^{p-1})w_t}_2
\]
and dominated convergence give strong convergence of the sources.
Taking the weak limit in the spatial term gives
\[
        w_t\in L^2_tW^{1,2}_x,\qquad Pw_t=apw^{p-1}w_t .
\]
The source is in $L^2$. Applying \eqref{cacc2} to $w_t$ and passing
to the limit as before gives $w_{tt}\in L^2$.

\smallskip
\noindent\emph{Bounds for the two first derivatives.}
We have enough regularity to apply \eqref{spatialtest} to $w_t$.
Let $\beta_\varepsilon(s)=(s^2+\varepsilon^2)^{1/2}$. For a
bounded nonnegative spatial test $\phi$ use
$\phi\beta_\varepsilon'(w_t)$ in the equation for $w_t$. Then
\begin{align*}
 \int\phi\,\partial_t\beta_\varepsilon(w_t)
       +\int\Gamma(\beta_\varepsilon(w_t),\phi)
 &=\int apw^{p-1}w_t\beta_\varepsilon'(w_t)\phi
   -\int\phi\beta_\varepsilon''(w_t)|Dw_t|^2\\
 &\le pA_*\int\phi\beta_\varepsilon(w_t).
\end{align*}
Here $\beta_\varepsilon''\ge0$ and
$s\beta_\varepsilon'(s)\le\beta_\varepsilon(s)$. The chain rule
and locality of the weak gradient give $P|w_t|\le pA_*|w_t|$ in
the limit. Also $w_t\in H^1_tL^2_x$, so the time continuity
needed for \eqref{mean} is available.

Choose a fixed small $\rho>0$ so that, for centers in a slightly
larger cylinder than $Q^-_1$, the preceding bounds hold on
$Q^-_{2\rho}(x,t)\subset Q^-_{3/2}$. By \eqref{mean},
\[
 \esssup_{Q^-_\rho(x,t)}|w_t|^2
 \le\frac{C}{\rho^2 |B_{2\rho}(x)|}
             \iint_{Q^-_{3/2}}w_t^2
 \le C\frac{|B_2|}{|B_{2\rho}(x)|}\le C(N,p,A_*).
\]
The last inequality follows from $B_2\subset B_4(x)$ and
\eqref{comparison}. For almost every time, \eqref{spatialtest}
now gives $\Delta w=w_t-g$ with bounded right hand side. On balls
$B$ of a fixed smaller radius the local Poisson estimate
\cite[Lemma~3.4]{ZZ} gives
\[
 \norm{|Dw|}_{L^\infty(\frac12 B)}
 \le C\left(\frac1{|B|}\int_B |w|+\norm{w_t-g}_{L^\infty(B)}\right)
 \le C(N,p,A_*).
\]
In the original variables $|Dw|=r|Du|/M_*$ and $w_t=r^2u_t/M_*$,
which proves \eqref{regbound}.

\smallskip
\noindent\emph{Traces in space.}
On a smaller cylinder we have in $L^2(B)$
\begin{equation}\label{timeint}
                  w(t)-w(s)=\int_s^t w_t(\xi)\dd\xi .
\end{equation}
The right hand side is a Bochner integral in $W^{1,2}(B)$.
Choose $s$ with $w(s)\in W^{1,2}(B)$. This identity gives
$w\in H^1_tW^{1,2}(B)$. Consequently, up to the terminal time,
\[
       w\in C_tW^{1,2}(B),\qquad w_t\in C_tL^2(B).
\]
The $L^2$ traces retain the essential bounds by approximation with
times at which the bounds hold. The function $g=aw^p$ is continuous
in time in $L^2(B)$ since the power is Lipschitz on $[0,1]$.
Thus both sides of
\[
 -\int_B\Gamma(w(t),\phi)=\int_B\big(w_t(t)-g(t)\big)\phi
 \qquad (\phi\in W^{1,2}_0(B))
\]
are continuous in time. The slice equation therefore holds at
\emph{every} time, including zero.

\smallskip
\noindent\emph{Pointwise continuity at the terminal time.}
To identify the left derivative at a prescribed point we still
need joint continuity of $w$ and $w_t$. Both satisfy an equation
$Pv=f$ with bounded source, with the two choices
\[
 (v,f)=(w,aw^p)\qquad\text{and}\qquad
 (v,f)=(w_t,apw^{p-1}w_t).
\]
We extend them separately across time zero, using only their
$L^2$ traces. Take a spatial cutoff
$\xi$ supported in $B$ and equal to one on a smaller ball. Extend
$\xi v(0)$ by zero to $X$ and set $v(t)=H_t(\xi v(0))$ for $t>0$,
where $H_t$ is the heat semigroup on $X$. This extension is bounded
and satisfies
\[
  \int_0^\delta\!\int_X |D H_t(\xi v(0))|^2
  =\tfrac12\big(\norm{\xi v(0)}_2^2-\norm{H_\delta(\xi v(0))}_2^2\big).
\]
Strong continuity of $H_t$ gives the same trace from both sides on
the smaller ball. Adding \eqref{timeweak} on the two time intervals
cancels the terms at zero. Thus $Pv=f$ holds across zero there,
with $f$ extended by zero.

On any symmetric cylinder $Q_\rho$ compactly contained in this
domain let $z$ solve $Pz=f$ with zero parabolic boundary data as
in Appendix~\ref{app:heat}. Then
\[
 \norm z_\infty\le2\rho^2\norm f_\infty,\qquad P(v-z)=0 .
\]
Subtract the midpoint of the essential range of $v-z$ and apply
\cite[Corollary~4.18]{LS} to this caloric function, which is
continuous in time in $L^2$ locally. For $0<\theta<1/4$, with
essential oscillations, this gives
\begin{align*}
 \osc_{Q_{\theta\rho}}v
 &\le C\theta^\gamma\osc_{Q_\rho}(v-z)+2\norm z_\infty\\
 &\le C\theta^\gamma\osc_{Q_\rho}v+C\rho^2\norm f_\infty .
\end{align*}
Fix $\theta$ with $C\theta^\gamma\le1/2$. At radius $\theta^j\rho$
the oscillation is at most
\[
  2^{-j}\osc_{Q_\rho}v+
  C\rho^2\norm f_\infty\sum_{i=0}^{j-1}2^{-(j-1-i)}\theta^{2i}.
\]
The sum is bounded by $2^{1-j}/(1-2\theta^2)$. Thus the oscillation
tends to zero locally uniformly in the center. We obtain continuous
representatives of $w$ and $w_t$ which agree on each slice with the
$L^2$ traces by time continuity. Both sides of \eqref{timeint} are
now continuous in space, so full support gives the identity at every
point. In particular,
\[
 \frac{w(x,t)-w(x,s)}{t-s}
 =\frac1{t-s}\int_s^t w_t(x,\xi)\dd\xi
 \longrightarrow w_t(x,t)\qquad (s\uparrow t),
\]
also at $t=0$.
\end{proof}

\subsection{Bochner's inequality and the energy density}\label{app:energy}

The Bochner inequality used in Section~\ref{sec:rcd} requires one
spatial derivative of the Laplacian. By Lemma~\ref{regularity}
the slice equation holds at every time, but this additional
derivative is only available at almost every time. We explain how
to integrate the slice estimates and recover the trace of
$\Gamma(u)$.

\smallskip
\noindent\emph{Spatial regularity.}
Let $w\in W^{1,2}$ on a ball with $\Delta w=g$ weakly and
$g\in W^{1,2}\cap L^\infty$. By \cite[Theorem~3.5]{ZZ}, on
smaller balls $\Gamma(w)\in W^{1,2}\cap L^\infty$ and, since $d>N$,
\begin{equation}\label{weakboch}
 \tfrac12\Delta\Gamma(w)\ge
       \tfrac1d g^2+\Gamma(w,g)-K\Gamma(w).
\end{equation}
This is tested against bounded nonnegative functions in $W^{1,2}_0$
with interior support. A partition of unity permits any compact
support inside the original ball.

Take $w=u$. By Lemma~\ref{regularity},
$g=u_t-u^p\in L^\infty\cap L^2_tW^{1,2}_x$ locally up to the top.
On almost every slice we may therefore use $\xi^2\Gamma(u)$ as a
test in \eqref{weakboch}, with $\xi$ a spatial cutoff. Expanding
the left hand side and dropping the nonnegative term containing
$g^2$ gives
\begin{align*}
 \tfrac12\int\xi^2|D\Gamma(u)|^2
 &\le -\int \xi\Gamma(u)\Gamma(\xi,\Gamma(u))\\
 &\quad+\int\xi^2\Gamma(u)\big(|Du||Dg|+K\Gamma(u)\big).
\end{align*}
The first term on the right satisfies
\[
 \left|\int \xi\Gamma(u)\Gamma(\xi,\Gamma(u))\right|
 \le \tfrac14\int\xi^2|D\Gamma(u)|^2
       +\int |D\xi|^2\Gamma(u)^2 .
\]
Using $2|Du||Dg|\le |Du|^2+|Dg|^2$ and absorbing the first
term gives
\[
 \int \xi^2|D\Gamma(u)|^2
 \le C\int\big[|D\xi|^2+(1+K)\xi^2\big]\Gamma(u)^2
       +C\int\xi^2\Gamma(u)|Dg|^2 .
\]
By \eqref{regbound} and the integrability of $|Dg|^2$, the right
hand side is integrable in time.

\smallskip
\noindent\emph{Time derivative and trace.}
We claim that
\begin{equation}\label{chain}
          \partial_t\Gamma(u)=2\Gamma(u,u_t)\quad\text{in }L^2_{\rm loc}.
\end{equation}
Indeed, polarization gives
\[
 \frac{\Gamma(u(t+h))-\Gamma(u(t))}{h}
 =\Gamma\left(u(t+h)+u(t),\frac{u(t+h)-u(t)}h\right).
\]
On an interior cylinder the two arguments on the right converge in
$L^2_tW^{1,2}_x$ to $2u$ and $u_t$ by Lemma~\ref{regularity}.
Since $\norm{\Gamma(f,g)}_1\le\norm{|Df|}_2\norm{|Dg|}_2$,
the right hand side converges in $L^1$. This identifies the
distributional derivative. It belongs to $L^2$ up to the top by
\[
 \iint|\Gamma(u,u_t)|^2
 \le \norm{|Du|}_\infty^2 \iint |Du_t|^2 .
\]
Thus $\Gamma(u)$ has a continuous $L^2$ trace. To identify it,
use $\Gamma(f)-\Gamma(g)=\Gamma(f+g,f-g)$ and Cauchy--Schwarz
to obtain
\begin{equation}\label{trace}
 \norm{\Gamma(f)-\Gamma(g)}_1
 \le(\norm{|Df|}_2+\norm{|Dg|}_2)\norm{|D(f-g)|}_2 .
\end{equation}
Applying \eqref{trace} to $u(t)$ and $u(s)$ and using
$u\in C_tW^{1,2}_x$ shows that $t\mapsto\Gamma(u(t))$ is continuous
in $L^1_x$ up to the top. On each smaller ball this map and the
continuous trace from \eqref{chain} agree almost everywhere in
time, and hence at every time.

This continuity also gives the measurability needed in the spatial
estimate. On a ball of finite measure every closed ball of $W^{1,2}$
is closed in $L^1$ by weak compactness. Separability of $W^{1,2}$
therefore gives strong measurability in this space after discarding
the exceptional times. Thus $\Gamma(u)\in L^2_tW^{1,2}_x$ locally
up to the top.

\smallskip
\noindent\emph{Composition.}
We also need these conclusions for $v=\Phi(t,u)$ with $\Phi$ smooth on
a neighborhood of the local range of $(t,u)$. In particular $\Phi$
may be a logarithm on a region where its argument is bounded away
from zero. We have
\[
 \Delta v=\Phi_u\Delta u+\Phi_{uu}\Gamma(u),\qquad
 v_t=\Phi_t+\Phi_u u_t .
\]
The first expression belongs locally to $L^\infty\cap L^2_tW^{1,2}_x$
by the spatial estimate for $\Gamma(u)$. The second belongs to
$L^2_tW^{1,2}_x$, and
\[
 v_{tt}=\Phi_{tt}+2\Phi_{tu}u_t+\Phi_{uu}u_t^2+\Phi_u u_{tt}\in L^2_{\rm loc}
\]
by the boundedness of $u_t$ and the $L^2$ bound for $u_{tt}$.
We may therefore apply \eqref{weakboch} on almost every slice and
\eqref{chain} in space-time to $v$. In particular,
\[
 \Gamma(v)\in L^2_tW^{1,2}_x\cap H^1_t L^2_x
\]
locally up to the top, and its trace at time $t$ is $\Gamma(v(t))$
by \eqref{trace}.

\subsection{Gradient bounds at a prescribed time}\label{app:prescribed}

The right hand side in a bound for the squared weak gradient in
Section~\ref{sec:rcd} is continuous. This allows us to recover both
a bound on each slice and the same pointwise bound for the slope.

\begin{lemma}\label{slicetrace}
Let $B$ be a ball and $I$ an open time interval, possibly with
its right endpoint adjoined. Suppose that $v,G$ are continuous on
$B\times I$, that $v\in C(I;W^{1,2}_{\rm loc}(B))$ and that
$|Dv|^2\le G$ almost everywhere on $B\times I$. Then for every
$t\in I$, $|Dv(t)|^2\le G(\cdot,t)$ almost everywhere on $B$.
Moreover, $v(\cdot,t)$ is locally Lipschitz and
\[
             \lip_x v(x,t)\le \sqrt{G(x,t)}
             \qquad\text{for every }x\in B ,
\]
where $\lip_x$ denotes the local slope with time fixed.
\end{lemma}

\begin{proof}
Fix $t\in I$ and a ball $B'\Subset B$. By Fubini's theorem we may
choose $t_i\uparrow t$ such that $\Gamma(v(t_i))\le G(\cdot,t_i)$
almost everywhere on $B'$. Taking $L^1$ norms on $B'$ gives
\[
 \norm{(\Gamma(v(t))-G(\cdot,t))_+}_1
 \le \norm{\Gamma(v(t))-\Gamma(v(t_i))}_1
       +\norm{G(\cdot,t_i)-G(\cdot,t)}_1 .
\]
The first term tends to zero by \eqref{trace} and the second by
uniform continuity on $\overline{B'}\times[t_1,t]$. Exhausting
$B$ by smaller balls proves the first assertion, also at an
included terminal time.

Fix the time and suppress it in the notation. Continuity and full
support give $G\ge0$ everywhere. For $x\in B$ take $\xi=1$ on
$B_r(x)$ supported in $\overline B_{2r}(x)\subset B$, with
$0\le\xi\le1$ and $|D\xi|\le1/r$. Multiplying $v-v(x)$ directly
by $\xi$ would introduce an error bounded by
$r^{-1}\sup_{B_{2r}(x)}|v-v(x)|$, which need not tend to zero.
We therefore truncate $v-v(x)$ first. The global Sobolev function
\[
     f_\varepsilon=\xi\max\{-\varepsilon,\min\{v-v(x),\varepsilon\}\}
\]
satisfies
\[
 |Df_\varepsilon|
 \le \xi |Dv|+\varepsilon |D\xi|
 \le \sup_{B_{2r}(x)}\sqrt G+\frac{\varepsilon}{r}
 \quad\text{almost everywhere}.
\]
The Sobolev-to-Lipschitz property gives this Lipschitz bound for
$f_\varepsilon$ itself, since it is continuous and $\mu$ has full
support. For fixed $\varepsilon>0$ it coincides with $v-v(x)$
near $x$, proving local Lipschitz continuity. Take the slope at
$x$, then let $\varepsilon\downarrow0$ and finally $r\downarrow0$.
We obtain
\[
 \lip v(x)=\limsup_{y\to x,\ y\ne x}
          \frac{|v(y)-v(x)|}{\mathrm d_X(x,y)}
          \le\sqrt{G(x)}
\]
with slope zero at an isolated point.
\end{proof}

\smallskip
\noindent\emph{Nonnegative solutions.}
We finish by justifying Remark~\ref{rem:nonnegative}. We use the estimates
for positive weak solutions, which also apply on manifolds.
Fix a ball $B$ compactly contained in the spatial domain and a
finite interval $[a,b]$ with $a$ strictly after the initial time.
We allow $b$ to be the terminal time. Suppose $0\le u\le M_*$
on $B\times[a,b]$.

We first construct positive solutions converging uniformly to $u$.
With the Dirichlet heat semigroup of Appendix~\ref{app:heat}, solve
\[
 w_\varepsilon(t)=\varepsilon+
 \int_a^t H^B_{t-s}
 \big[(u(s)+w_\varepsilon(s))^p-u(s)^p\big]\dd s .
\]
Indeed, put $C_0=p(M_*+1)^q$ and take $\varepsilon e^{C_0(b-a)}\le1$.
Starting with the constant $\varepsilon$, the iterates are nondecreasing
by positivity of the semigroup. If the preceding iterate is bounded
by $\varepsilon e^{C_0(t-a)}$, the next one is at most
\[
 \varepsilon+C_0\int_a^t\varepsilon e^{C_0(s-a)}\dd s
       =\varepsilon e^{C_0(t-a)}
\]
by the mean value theorem and the $L^\infty$ contraction property.
Dominated convergence gives the integral equation. Thus
$u_\varepsilon=u+w_\varepsilon$ solves \eqref{LE} weakly by the
construction in Appendix~\ref{app:heat}, with
$\varepsilon\le u_\varepsilon-u\le\varepsilon e^{C_0(b-a)}$.
These bounds hold for the continuous representatives at all
interior points and up to time $b$.

Fix $R'<R$ and $T'<T$. Choose the preceding cylinder large enough
that the estimates with parameters $R',T'$ apply to $u_\varepsilon$
at all centers in a small backward neighborhood of $(o,0)$.
Writing $\Lambda'=(R')^{-2}+(T')^{-1}+K$, we have there
\[
 \lambda |Du_\varepsilon|^2+\delta u_\varepsilon^{p+1}
 \le C\Lambda' u_\varepsilon^2+\tfrac12\partial_t(u_\varepsilon^2)
\]
almost everywhere, with $\delta=1$ for the interior estimate.
Here and below the constants in the gradient estimates are
independent of $\varepsilon,R',T'$. Apply \eqref{cacc} locally to
$w_\varepsilon$, whose source $(u+w_\varepsilon)^p-u^p$ tends
uniformly to zero. It follows that $|Dw_\varepsilon|\to0$ in
$L^2$ on smaller cylinders. Hence $|Du_\varepsilon|^2\to |Du|^2$
in $L^1$ there. Passing to the limit in distributions gives
\[
 \lambda |Du|^2\le C\Lambda' u^2+u u_t-\delta u^{p+1}
 \quad\text{almost everywhere}.
\]
The right hand side is continuous by Lemma~\ref{regularity}.
Lemma~\ref{slicetrace} now gives the bound at the prescribed time,
including the slope bound at the center. Letting $R'\uparrow R$
and $T'\uparrow T$ gives the assertion. At points where $u>0$,
division by $u^2$ recovers the logarithmic estimates. Taking
$\lambda=\delta=1/2$ in the terminal estimate gives \eqref{seed}
as in Subsection~\ref{proof:reduction}, since its hypothesis
implies $u>0$.

\end{document}